\documentclass[11pt,a4paper]{amsart}
\usepackage[T1]{fontenc}
\usepackage[utf8]{inputenc}
\usepackage{lmodern}
\usepackage[margin=30mm]{geometry}
\usepackage{microtype}
\usepackage{amsmath,amssymb,amsthm,mathtools,mathrsfs}
\usepackage[shortlabels]{enumitem}
\usepackage{xcolor}
\usepackage[colorlinks=true,linkcolor=blue!55!black,
  citecolor=blue!55!black,urlcolor=blue!55!black]{hyperref}
\usepackage{comment}

\newcommand{\R}{\mathbb R}
\newcommand{\N}{\mathbb N}

\newcommand{\F}{\mathcal F}
\newcommand{\T}{\mathcal T}
\newcommand{\U}{\mathcal U}
\newcommand{\Lipz}{\operatorname{Lip}_0}
\newcommand{\Lip}{\operatorname{Lip}}
\newcommand{\Cyl}{\operatorname{Cyl}}

\newcommand{\sgn}{\operatorname{sgn}}
\newcommand{\norm}[1]{\left\lVert #1\right\rVert}

\newcommand{\pair}[2]{\left\langle #1,#2\right\rangle}

\DeclareMathOperator{\bs}{bs}

\theoremstyle{plain}
\newtheorem{theorem}{Theorem}[section]
\newtheorem{proposition}[theorem]{Proposition}
\newtheorem{lemma}[theorem]{Lemma}
\newtheorem{corollary}[theorem]{Corollary}

\theoremstyle{definition}
\newtheorem{definition}[theorem]{Definition}
\theoremstyle{remark}
\newtheorem{remark}[theorem]{Remark}

\theoremstyle{plain}
\newtheorem{thmx}{Theorem}

\begin{document}
\title[Isomorphic properties of Lipschitz-free spaces]
{On isomorphic properties of Lipschitz-free spaces related to weak compactness}
% Author information is left to the collaborators.
\author[Z. Silber]{Zden\v{e}k Silber}
\address{Institute of Mathematics of the Czech Academy of Sciences, \v{Z}itn\'{a} 25, 115 67 Prague 1, Czech Republic}
\email{zdesil@seznam.cz}

\thanks{The author was supported by the project L100192501 funded by the "Programme to support prospective human resources -- post Ph.D. candidates" of the Czech Academy of Sciences and RVO 67985840.}

\date{\today}

\subjclass[2020]{46B20, 46B50 (Primary); 46B07, 46B10, 46B80, 46E40 (Secondary)}

\keywords{Lipschitz-free space, weak sequential completeness, property $(V^*)$ super weak compactness, Schur property, Banach-Saks property, Bochner space}

\begin{abstract}
    We investigate isomorphic properties in Lipschitz-free spaces where the underlying pointed metric space is a subset of a Banach space. In particular, we show that Lipschitz-free spaces over reflexive Banach spaces are weakly sequentially complete, and that $\F(\ell_1)$ has properties $(V^*)$ and (R) (in particular, $\F(\ell_1)$ has the weak Banach-Saks property, is weakly sequentially complete and does not contain $c_0$). These results extend previously known results for Lipschitz-free spaces over superreflexive Banach spaces and contrast the result of Bourgain that $c_0$ is finitely representable in $\F(\ell_1)$. Further, for every countable ordinal $\xi$, we give a sufficient condition for $\F(X)$ to have the weak $\xi$-Banach-Saks property. These results give examples of Lipschitz-free spaces which are weakly sequentially complete (or have the weak Banach-Saks property) but fail property (R). Finally, we illustrate limitations of results of this type by showing that the Schur dual space of Talagrand \cite{Talagrand} has Lipschitz-free space that fails property (R).
\end{abstract}

\maketitle

This paper is dedicated to understanding isomorphic properties of Lipschitz-free spaces when the underlying metric space is a (subset of a) Banach space. In the simplest case, when our Banach space $X$ has dimension $1$, the Lipschitz-free space $\F(X)$ is isometric to $L_1$ (see e.g. \cite[Example 2.1]{GodefroySurvey}). However, not much is known about the structure of $\F(X)$ if $\operatorname{dim} X \geq 2$. Some properties are known: If $X$ is superreflexive, then $\F(X)$ has property (R) \cite{SilberR} (that is, every weakly precompact subset of $\F(X)$ is relatively super weakly compact, see Section \ref{sec:preliminaries} for further explanation), and in particular $\F(X)$ is weakly sequentially complete and has the weak Banach-Saks property (weak sequential completeness was proved in \cite{CDW} for finite-dimensional spaces and in \cite{ANPP,KP} for superreflexive spaces). Note that there were no known examples of Banach spaces $X$ for which $\F(X)$ is weakly sequentially complete but does not have the stronger property (R) (and similarly for the weak Banach-Saks property). Further, for compact subsets $K$ of superreflexive spaces, $\F(K)$ has Pe\l czy\'nski's property $(V^*)$ \cite{KP} (which is stronger than weak sequential completeness and is incomparable to property (R)). On the other hand, Bourgain \cite{BourgainCotype} proved that $\F(\ell_1)$ has trivial cotype (equivalently, $c_0$ is finitely representable in $\F(\ell_1)$ \cite[Theorem 11.1.14.]{AlbiacKalton}) and it was unknown whether one can find a full isomorphic copy of $c_0$ in $\F(\ell_1)$ (see e.g. \cite[Question 4]{CDW}).

Recently, Cúth and Kalenda \cite{CuthKalenda} provided useful representation theorems for Lipschitz-free spaces over separable Banach spaces using Gaussian measures and cylindrical functions, extending previously known results in finite-dimensional spaces \cite{CDW,CuthKalendaKaplicky2017}, and applied them to answer the question for which Banach spaces $X$ one has that $\F(X)$ is complemented in the bidual. These representations turn out to be very useful and will be heavily exploited in this paper.

Our first main result is an extension of the positive results mentioned above. It shows that we can weaken the assumption of superreflexivity of $X$ to just reflexivity and still obtain weak sequential completeness of the Lipschitz-free $\F(X)$ (although the stronger property (R) may fail). It also gives a sufficient condition on $X$ for $\F(X)$ to have the weak Banach-Saks property (we actually give a proof for the higher-order variants of the weak $\xi$-Banach-Saks property defined by Argyros, Mercourakis and Tsarpalias in \cite{AMT}). Further, it allows us to pass from such spaces to their $\ell_1$-sums and in particular we get the surprising result that $\F(\ell_1)$ (note that $\ell_1$ is just the $\ell_1$-sum of the superreflexive Banach spaces $\R$) has very strong isomorphic properties, contrasting the cotype result of Bourgain \cite{BourgainCotype} mentioned above and answering \cite[Question 4]{CDW} in the negative.

\begin{thmx} \label{thm:main}
Let $Y$ be isomorphic to a closed subspace of
$E=(\bigoplus_{\gamma\in\Gamma}E_\gamma)_{c_0}$, and let $M$ be a
metric space admitting a bi-Lipschitz embedding into $Y^*$. 
\begin{enumerate}[$(a)$]
\item If every $E_\gamma$ is reflexive, then $\F(M)$ is weakly sequentially complete. If $M$ is compact, then $\F(M)$ moreover has Pe\l czy\'nski's property $(V^*)$.
\item If every $E_\gamma$ is superreflexive, then $\F(M)$ has property $(R)$.
\item Let $\xi<\omega_1$. If for every $\gamma \in \Gamma$ the Bochner space $L_2([0,1],E_\gamma^*)$ has the $\xi$-Banach-Saks property, then $\F(M)$ has the weak $\xi$-Banach-Saks property.
\end{enumerate}
\end{thmx}

Theorem \ref{thm:main} will be proved in Section \ref{sec:ProofofA} below. The assumptions of Theorem \ref{thm:main} (c) above seem less natural than those in (a) and (b): this is because, unlike reflexivity and superreflexivity, Banach-Saks properties do not automatically pass to Bochner $L_2$-spaces \cite{Schachermayer} and this is what is required in the proofs. Further, note that $L_2([0,1],E_\gamma^*)$ has the $\xi$-Banach-Saks property if and only if $L_2(\lambda,E_\gamma^*)$ has the $\xi$-Banach-Saks property for every positive Radon measure defined on a compact metrizable space (see the proof of Theorem \ref{thm:main}). Note that the case $\xi=0$ recovers the classical weak Banach-Saks property.

Theorem \ref{thm:main} has the following immediate consequences.

\begin{thmx} \label{thm:consequences}
    \begin{enumerate}
        \item If $X$ is reflexive, then $\F(X)$ is weakly sequentially complete,
        \item If $L_2([0,1],X)$ has the Banach-Saks property, then $\F(X)$ has the weak Banach-Saks property,
        \item $\F(\ell_1)$ has properties $(V^*)$ and (R). In particular, $\F(\ell_1)$ does not contain $c_0$ and has the weak Banach-Saks property.
    \end{enumerate}
\end{thmx}

\begin{proof}
    The point (1) follows immediately from Theorem \ref{thm:main} (a) by taking $\Gamma$ to be a singleton $\{\gamma\}$ and $Y = E_\gamma = X^*$ (identifying $X$ with $X^{**} = Y^*$).
    
    For the point (2) note that the hypothesis that $L_2([0,1],X)$ has the Banach-Saks property implies that $X$ has the Banach-Saks property and thus is reflexive. Hence, (2) follows from Theorem \ref{thm:main} (c) by taking $\Gamma$ to be a singleton $\{\gamma\}$ and $Y = E_\gamma = X^*$ (identifying $X$ with $X^{**} = Y^*$).
    
    The property (R) for (3) follows from Theorem \ref{thm:main} (b) by taking $E_\gamma = \R$ for every $\gamma \in \N$ and $Y = E = c_0$. The property $(V^*)$ for (3) follows from \ref{thm:main} (a) and the fact that we have compact reduction for property $(V^*)$ when the ambient space is $\ell_1$ by \cite[Proposition 2.11(e), Remark 2.12.]{AliagaPerneckaQuero}
\end{proof}

Let us note that the reason why we don't have an analogous statement for property $(V^*)$ for non-compact $M$ in Theorem \ref{thm:main} is that we do not have a full compact reduction theorem for property $(V^*)$. Some partial results and discussion about compact reduction and property $(V^*)$ can be found in \cite{AliagaPerneckaQuero}.

One of the reasons why it is useful to have the higher-order Banach-Saks properties in Theorem \ref{thm:main} (c) is the following. It was proved in \cite[p.162]{AMT} that every separable reflexive Banach space has the $\xi$-Banach-Saks property for some countable ordinal $\xi$. Hence, for any separable reflexive Banach space $X$, the Bochner space $L_2([0,1],X)$ is separable and reflexive and there exists $\xi < \omega_1$ such that it has the $\xi$-Banach-Saks property. Similarly as above we get that $\F(X)$ has the weak $\xi$-Banach-Saks property -- we have just proved that for every separable reflexive Banach space $X$ the Lipschitz-free space $\F(X)$ has the weak $\xi$-Banach-Saks property for some countable $\xi$. This applies e.g. for $X$ being the Baernstein space \cite{Baernstein}, since it is separable and reflexive, $\F(X)$ has the weak $\xi$-Banach-Saks property for some countable $\xi$, and since $X$ does not have the weak Banach-Saks property and embeds in $\F(X)$ by \cite[Theorem 3.1.]{GK}, necessarily $\xi > 0$.

We also get the following corollary that separates some isomorphic properties of Lipschitz-free spaces. To the best of our knowledge, these results were unknown before.

\begin{thmx}\label{thm:examples}
    \begin{enumerate}
        \item Let $X$ be a reflexive Banach space which is not superreflexive. Then $\F(X)$ is weakly sequentially complete but fails property (R).
        \item Let $X$ be a Banach space for which $L_2([0,1],X)$ has the Banach-Saks property but which is not superreflexive. Then $\F(X)$ has the weak Banach-Saks property but fails property (R).
        \item Let $X$ be a reflexive space which fails the Banach-Saks property. Then $\F(X)$ is weakly sequentially complete but fails the weak Banach-Saks property.
    \end{enumerate}
\end{thmx}

\begin{proof}
    Note that every Banach space $X$ which is not superreflexive contains a separable subspace which is not superreflexive (take a nonreflexive Banach space $Y$ which is finitely representable in $X$ and a bounded sequence $(y_n)$ in $Y$ without weakly convergent subsequence -- it is clear that the closed linear span of $(y_n)$ is nonreflexive and finitely representable in a separable subspace of $X$). Similarly every Banach space which fails the Banach-Saks property contains a separable subspace which fails the Banach-Saks property (take a subspace spanned by a bounded sequence without Ces\`aro summable subsequence).
    
    All of the points (1)--(3) thus follow from Theorem \ref{thm:consequences} and the fact that every separable subspace $Z$ of a Banach space $X$ embeds in $\F(X)$ (by \cite[Theorem~3.1]{GK} $Z$ embeds in $\F(Z) \subseteq \F(X)$). For (1) and (2) note that reflexive subspaces of spaces with property (R) are necessarily superreflexive (this follows immediately by applying property (R) on the weakly compact unit ball of the subspace) and for (3) note that reflexive subspaces of spaces with the weak Banach-Saks property have the Banach-Saks property (this again follows by applying the weak Banach-Saks property to the weakly compact unit ball of the reflexive subspace).
\end{proof}

An example of a Banach space that satisfies the assumptions of Theorem \ref{thm:examples} (1),(2) is $X = (\bigoplus_{n \in \N} \ell_1^n)_{\ell_2}$. Indeed, the fact that $X$ is reflexive and not superreflexive is standard. We will now show that $L_2([0,1],X)$ has the Banach-Saks property. We have the canonical identification
$$
 L_2([0,1],X) = \left(\bigoplus_{n=1}^\infty L_2([0,1],\ell_1^n)\right)_{\ell_2}.
$$
As the spaces $\ell_1^n$, $n \in \N$, are finite-dimensional, the spaces $L_2([0,1],\ell_1^n)$ have the Banach-Saks property (they are isomorphic to a Hilbert space). Since the Banach-Saks property passes to $\ell_2$-sums \cite{Partington}, $L_2([0,1],X)$ has the Banach-Saks property as required. For Theorem~\ref{thm:examples}~(3) we can take $X$ to be the Baernstein space \cite{Baernstein}. Note that we still do not have an example of a Banach space $X$ such that $\F(X)$ has the weak Banach-Saks property but is not weakly sequentially complete.

We prove Theorem \ref{thm:main} in Section \ref{sec:ProofofA} by a unified method. We start from a suitable class $\mathscr{I}$ of bounded subsets of Banach spaces and associate with it a canonical quantification $\rho_{\mathscr{I}}$ (similar approaches were used in the literature before, see e.g. \cite{ChenCheng,ChengEtAl,KunzeSchluechtermann}). Theorem~\ref{thm:suitcomp} then identifies sufficient conditions under which every bounded $(V^*)$-set in a Lipschitz-free space belongs to the chosen suitable class $\mathscr{I}$. The specific choices of suitable classes of relatively weakly compact, relatively super weakly compact, and $\xi$-Banach-Saks sets lead to the three parts of Theorem~\ref{thm:main}. For the first two classes the canonical quantifications are respectively the De Blasi measure $\beta$ of weak noncompactness \cite{DeBlasi} and the measure $\sigma$ of super weak noncompactness defined by Kun Tu \cite{Tu}. For $\xi$-Banach-Saks sets we obtain canonical quantifications which differ from the quantifications $\bs_\xi$ and $\bs_\xi^s$ introduced in \cite{SilberXi} (with the classical Banach-Saks case recovered at $\xi=0$).

We will give a sufficient condition for a bounded subset $W \subseteq \F(C)$ to not be a $(V^*)$-set in Lemma \ref{lem:cutoff-detection} ($C$ being a compact convex subset of $Y^*$ containing $0$) which might be of independent interest, this condition is based on the ideas of Bourgain \cite{BourgainWeak,BourgainDP} and similar ideas were applied in Lipschitz-free spaces before \cite{CDW,KP,SilberR}. Then we show that, under appropriate assumptions, any bounded subset $W \subseteq \F(C)$ with $\rho_{\mathscr{I}}(W) > 0$ satisfies this condition. In the case of Theorem \ref{thm:main} (a) and $\rho_{\mathscr{I}}=\beta$, we get that any bounded $W$ which is not relatively weakly compact is not a $(V^*)$-set, which gives property $(V^*)$ and weak sequential completeness of $\F(C)$; in the case of Theorem \ref{thm:main} (b) and $\rho_{\mathscr{I}}=\sigma$ we get that any such $W$ which is not relatively super weakly compact is not relatively weakly compact, which gives property (R) of $\F(C)$; and finally, for Theorem~\ref{thm:main}(c), taking $\mathscr{I}$ to be the $\xi$-Banach-Saks class shows that every relatively weakly compact subset of $\F(C)$ is a $\xi$-Banach-Saks set, hence $\F(C)$ has the weak $\xi$-Banach-Saks property. We then prove a general version of a compact reduction theorem for suitable classes to lift this result from an arbitrary compact convex $C$ to the whole metric space $M$.

Our version of compact reduction theorem may be of independent interest and works for any property of the Lipschitz-free space which is of the type \textit{"Every weakly precompact subset is in a suitable class $\mathscr{I}$"} or \textit{"Every relatively weakly compact subset is in a suitable class $\mathscr{I}$"}. These properties include weak sequential completeness and the Schur property (previously proved in \cite{ANPP}), property (R) (previously proved in \cite{SilberR}) and weak $\xi$-Banach-Saks property (the case $\xi = 0$ was proved by Aliaga, Grelier and Procházka and is presented in \cite[Proposition 4.1.]{SilberR}).

As mentioned before, $\F(X)$ has property (R) when $X$ is superreflexive (\cite{SilberR} or Theorem \ref{thm:main} (b)) or when $X = \ell_1$ (Theorem \ref{thm:consequences} (3)). As every Banach space with property (R) which does not contain $\ell_1$ is necessarily superreflexive \cite[Proposition 2.4]{SilberR}, one might ask whether it is true that $X$ has property (R) if and only if $\F(X)$ has property (R). We will show that this is not the case.

\begin{thmx}\label{main:Schur}
    There exists a dual Schur space $X$ with an unconditional basis such that both the Bochner space $L_1([0,1],X)$ and the Lipschitz-free space $\F(X)$ fail property (R).
\end{thmx}
Note that Schur property implies property (R) \cite[Examples 2.3.]{SilberR}, so the Schur space $X$ from Theorem \ref{main:Schur} has property (R). This shows that property (R) passes neither to $L_1$ Bochner spaces, nor to Lipschitz-free spaces. Theorem \ref{main:Schur} will be proved in Corollary \ref{cor:Lone} and Theorem \ref{thm:free} below. The example is the classical example of a Schur dual space constructed by Talagrand \cite{Talagrand} to answer some questions regarding the Dunford-Pettis property in spaces of vector valued functions.

The paper is organized as follows. Section~\ref{sec:preliminaries} collects preliminary notions. Section~\ref{sec:ProofofA} develops the suitable-class method, identifies the canonical quantifications for our applications, and proves all three parts of Theorem~\ref{thm:main} and the final section proves the counterexample for Theorem \ref{main:Schur}.

\section{Preliminaries}\label{sec:preliminaries}

In this section we collect the background used throughout the paper. All Banach spaces and Lipschitz functions are real.

\subsection{Lipschitz-free spaces}\label{subsec:LF-prelim}

Let $(M,d)$ be a pointed metric space with distinguished point $0 \in M$. We denote by $\Lipz(M)$ the Banach space of all real-valued Lipschitz functions on $M$ that vanish at $0$, equipped with the Lipschitz-constant norm
$$
 \|f\|_{\Lip}=\sup_{x\ne y}\frac{|f(x)-f(y)|}{d(x,y)}.
$$
For $x\in M$, evaluation at $x$ defines a functional $\delta(x) \in \Lipz(M)^*$ by $\langle\delta(x),f\rangle=f(x)$. The \emph{Lipschitz-free space} over $M$ is defined as
$$
  \F(M)=\overline{\operatorname{span}}\{\delta(x):x\in M\}
      \subseteq\Lipz(M)^*.
$$
The map $\delta:M\to\F(M)$ is an isometric embedding and the
natural pairing gives an isometric identification
$\F(M)^*=\Lipz(M)$.

The Lipschitz-free space enjoys the following universal property. For every Banach space $Z$ and every Lipschitz map $F: M \to Z$ with $F(0)=0$, there is a unique bounded linear operator $\widehat F:\F(M)\to Z$ such that $\widehat F\delta(x)=F(x)$ and $\|\widehat F\|=\|F\|_{\Lip}$.

For $N\subseteq M$ containing $0$, the canonical inclusion $\F(N)\hookrightarrow\F(M)$ is isometric (by McShane's extension theorem). The free space is unchanged when $M$ is replaced by its metric completion. A base-point preserving bi-Lipschitz equivalence between two metric spaces induces a Banach-space isomorphism between their free spaces. We shall use these facts, without further comment, when passing to compact subsets and replacing metrics by equivalent ones.

For further background about Lipschitz-free spaces see the book \cite{Weaver} or the survey paper \cite{GodefroySurvey}.

\subsection{Gaussian measures on Banach spaces}\label{subsec:gaussian-prelim}

For $m \in \R$ and $\sigma > 0$ let $N(m,\sigma^2)$ be the Gaussian probability measure on $\R$, with density
$$dN(m,\sigma^2)(s) = \sqrt{\frac{1}{2\pi \sigma^2}}\exp \left(-\frac{(s-m)^2}{2 \sigma^2} \right) ds$$
We distinguish the special case $\nu = N(0,1)$ and denote by $\Phi : s \mapsto \nu((-\infty,s])$ its distribution function. We also consider the degenerate case when $\sigma^2 = 0$, we write $N(m,0) = \delta_m$ for the Dirac mass at $m$. 

Let $X$ be a separable Banach space. A Borel probability measure $\Gamma$ on $X$ is \emph{Gaussian} if, for every $x^*\in X^*$, the image measure $(x^*)_\#\Gamma$ is of the form $N(m_{x^*},\sigma_{x^*}^2)$ for some $m_{x^*} \in \R$ and $\sigma^2_{x^*} \geq 0$. It is \emph{centered} if $m_{x^*}=0$ for every $x^*\in X^*$ and \emph{non-degenerate} if $\sigma_{x^*}>0$ for every nonzero $x^*\in X^*$. Every nonzero separable Banach space admits a non-degenerate Gaussian probability measure \cite[Fact~2.5]{CuthKalenda}.

We note that if $X$ is separable and $\Gamma$ is a nondegenerate Gaussian measure on $X$, then every $\varphi \in \Lip_0(X)$ has a G\^ateaux derivative $\Gamma$-almost everywhere \cite[Proposition~2.6(D)]{CuthKalenda}. Further, for $X\ne\{0\}$, the representation
theorem of C\'uth and Kalenda \cite[Theorem~B]{CuthKalenda} gives an
isometric quotient $S:L_1(\Gamma,X)\to\F(X)$ determined by
$$
  \langle Sg,\varphi\rangle
  =\int_X D\varphi(x)[g(x)]\,d\Gamma(x),
  \qquad g\in L_1(\Gamma,X),\ \varphi\in\Lip_0(X).
$$
For more information about Gaussian measures, see \cite[Subsection 2.4.]{CuthKalenda} and the book \cite{BogachevGaussian}.

We will need the following lemma about generating a Gaussian measure on a separable Banach space.

\begin{lemma}\label{lem:gaussian-series}
    Let $X$ be a separable Banach space, let $(x_k)_{k \in \N} \subseteq X$ satisfy $\sum_{k=1}^\infty \|x_k\|<\infty$, and let $(Z_k)_{k \in \N}$ be independent standard Gaussian random variables on a probability space $(\Omega,\mathcal A,\mathbb P)$. Then the formal series
    $$
      G=\sum_{k=1}^\infty Z_k x_k
    $$
    converges absolutely $\mathbb{P}$-almost everywhere and converges in $L_1(\mathbb P,X)$. Its sum induces a centered Gaussian measure $\Gamma = G_\# \mathbb{P}$ on $X$. More precisely, for every $x^* \in X^*$ we have
    $$
      (x^*)_\#\Gamma=N\bigl(0,\sigma_{x^*}^2\bigr),
      \qquad
      \sigma_{x^*}^2=\sum_{k=1}^\infty |x^*(x_k)|^2.
    $$
    In particular, $\Gamma$ is non-degenerate if and only if $\overline{\operatorname{span}}\{x_k:k \in \N\}=X$.
\end{lemma}

\begin{proof}
Since $\norm{Z_k x_k}_{L_1(\mathbb{P},X)} =\sqrt{\frac{2}{\pi}}\norm{x_k}$, the series $G$ converges absolutely in $L_1(\mathbb P,X)$. Moreover, by the monotone convergence theorem,
$$
  \int_\Omega \sum_{k=1}^\infty \|Z_k(\omega)x_k\|\,d\mathbb P(\omega)
  = \sum_{k=1}^\infty \|Z_k x_k\|_{L_1(\mathbb P,X)} < \infty.
$$
Thus the series also converges absolutely for $\mathbb{P}$-almost every $\omega\in\Omega$. On the exceptional $\mathbb{P}$-null set, we define $G(\omega) = 0$. Then the function $G: \Omega \rightarrow X$ is strongly measurable, being the almost everywhere limit of the strongly measurable partial sums.

Fix $x^*\in X^*$, then for $\mathbb{P}$-almost every $\omega \in \Omega$
$$
  x^*(G(\omega)) = \sum_{k=1}^\infty Z_k(\omega) x^*(x_k).
$$
By independence, each partial sum $\sum_{k=1}^n Z_k x^*(x_k)$ is a Gaussian random variable with distribution $N(0,\sum_{k=1}^n |x^*(x_k)|^2)$. Dominated convergence applied to the characteristic function of the partial sum then gives that the limit $x^*(G)$ is Gaussian with distribution $N(0, \sum_{k=1}^\infty |x^*(x_k)|^2)$.

For the criterion for non-degeneracy note that $\sigma_{x^*}^2 = 0$ if and only if $x^*(x_k) = 0$ for every $k \in \N$. If $\overline{\operatorname{span}}\{x_k:k \in \N\}=X$, then this implies that $x^* = 0$, if $\overline{\operatorname{span}}\{x_k:k \in \N\} \neq X$ this can happen for nonzero $x^*$ by Hahn-Banach theorem.
\end{proof}

\subsection{Isomorphic properties related to weak compactness}\label{subsec:weak-prelim}

In this section we recall the needed isomorphic properties that will be discussed in the paper.

A sequence $(x_n)$ in a Banach space $X$ is \emph{weakly Cauchy} if the scalar sequence $(x^*(x_n))$ is convergent for every $x^*\in X^*$ (equivalently, by the uniform boundedness principle, if there exists $x^{**} \in X^{**}$ such that $(x_n)$ weak* converges to $x^{**}$). A Banach space $X$ is \emph{weakly sequentially complete} if every weakly Cauchy sequence in $X$ is weakly convergent (equivalently, if $X$ is weak* sequentially closed in $X^{**}$). We say that $X$ has the \emph{Schur property} if every weakly convergent sequence in $X$ is norm convergent. Clearly, Schur property implies weak sequential completeness.

A bounded set $A \subseteq X$ is \emph{weakly precompact} if every sequence in $A$ admits a weakly Cauchy subsequence. Equivalently, by Rosenthal's $\ell_1$ theorem, $A$ contains no sequence equivalent to the canonical basis of $\ell_1$. Combining this with the Eberlein-\v Smulian theorem, one obtains the well-known useful characterization: $X$ is weakly sequentially complete if and only if every weakly precompact subset of $X$ is relatively weakly compact, and $X$ has the Schur property if and only if every weakly precompact subset of $X$ is relatively compact.

\subsection{Super weak compactness}\label{subsec:SWC}

Following \cite{LancienRaja} and \cite{SilberR}, we now recall the definition of super weakly compact sets and the related property (R). For a free ultrafilter $\U$ on $\N$ and a Banach space $X$ set
$$
 X_{\U}=\ell_\infty(X)/\mathcal N_{\U},\qquad
 \mathcal N_{\U}=\{(x_n)\in\ell_\infty(X):
                  \lim_{\U}\|x_n\|=0\}.
$$
Its elements will be denoted by $[(x_n)]_{\U}$, with norm $\|[(x_n)]_{\U}\|=\lim_{\U}\|x_n\|$. For a nonempty bounded set $A\subseteq X$, we define $A_\U$ to be the subset of $X_\U$ formed by elements that admit a representative from $A$, more precisely
$$
 A_{\U}=\{[(a_n)]_{\U}: a_n\in A\text{ for all }n \in \N\}.
$$
We say that $A$ is \emph{relatively super weakly compact} if $A_{\U}$ is relatively weakly compact in $X_{\U}$ for every free ultrafilter $\U$ on $\N$. A weakly closed relatively super weakly compact set is called \emph{super weakly compact}. Note that super weak compactness implies weak compactness and is implied by norm compactness. One can think of it as a localization of superreflexivity in the same way as weak compactness is a localization of reflexivity (the unit ball of $X$ is super weakly compact if and only if $X$ is superreflexive).

We say that $X$ has \emph{property $(R)$} if every weakly precompact subset of $X$ is relatively super weakly compact. It was proved in \cite[Corollary~2.10]{SilberWSC} that this is equivalent to requiring that every weakly compact subset of $X$ is super weakly compact; no additional weak sequential completeness assumption is needed. In particular, property (R) lies between Schur property and weak sequential completeness. Further, property (R) implies the weak Banach-Saks property \cite[Proposition 2.5.]{SilberR}.

\subsection{Pe\l czy\'nski's property $(V^*)$} \label{subsec:V*}

We now recall the notions of WUC series and Pe\l czy\'nski's property $(V^*)$.

A formal series $\sum_{n=1}^{\infty}x_n$ in a Banach space $X$ is \emph{weakly unconditionally Cauchy} (WUC) if
$$
 \sum_{n=1}^{\infty}|x^*(x_n)|<\infty
   \qquad \text{for every }x^*\in X^*,
$$
or, equivalently, if
\[
 \sup\Bigl\{\bigl\|\sum_{n\in F}a_nx_n\bigr\|:
       F\subseteq\N\text{ finite},\ |a_n|\le1\Bigr\}<\infty.
\]

A bounded set $A\subseteq X$ is a \emph{$(V^*)$-set} if for every WUC series $\sum_n x_n^*$ in $X^*$ one has
$$
 \lim_{n\to\infty}\sup_{x\in A}|x_n^*(x)|=0.
$$
One can think of $(V^*)$-sets as a weakening of the notion of weakly precompact sets -- a bounded subset $A$ of a Banach space $X$ is a $(V^*)$-set if and only if $A$ does not contain a sequence equivalent to the $\ell_1$ basis whose closed linear span is complemented in $X$ \cite[Proposition 1.1.]{Bombal}. This in particular implies that being a $(V^*)$-set depends on the ambient space. More specifically, suppose that $Y$ is a subspace of a Banach space $X$ and $A \subseteq Y$. If $A$ is a $(V^*)$-set in $Y$, then $A$ is a $(V^*)$-set in $X$, as any sequence in $A$ equivalent to the $\ell_1$ basis with span complemented in $X$ will have span complemented in $Y$ as well. However, it may happen that $A$ contains a sequence equivalent to the $\ell_1$ basis, whose span is complemented in $Y$ but not complemented in $X$.

A Banach space $X$ has \emph{Pe\l czy\'nski's property $(V^*)$} if every bounded $(V^*)$-set is relatively weakly compact. It follows from the observation from the previous paragraph that property $(V^*)$ implies weak sequential completeness.

For more information about property $(V^*)$ and $(V^*)$-sets see \cite{AliagaPerneckaQuero,Bombal}.

\subsection{Banach-Saks properties and their higher order variants}\label{sec:xi-BS}

A sequence $(x_n)$ in a Banach space is \emph{Ces\`aro convergent} if the sequence of its arithmetic means $(\frac{1}{m}\sum_{k=1}^{m}x_k)_m$ converges in norm. A bounded set $A\subseteq X$ is a \emph{Banach-Saks set} if every sequence in $A$ admits a Ces\`aro convergent subsequence. It is a \emph{weak Banach--Saks set} if this is required only for the weakly convergent sequences in $A$. We say that a Banach space $X$ has the (weak) Banach-Saks property if the unit ball $B_X$ is a (weak) Banach-Saks set. A nice reference about Banach-Saks properties is \cite{LopezAbadRuizTradacete}. These notions were quantified in \cite{BKS}.

% ----------------------------------------------------------------------
% Higher-order material placed in the Banach--Saks preliminaries.
% ----------------------------------------------------------------------

We now recall the higher-order Banach-Saks properties introduced by Argyros, Mercourakis and Tsarpalias in \cite{AMT}. We use the notation of \cite{SilberXi}, in particular, for an infinite $N \subseteq \N$ we write $[N]$ for the family of all infinite subsets of $N$. Throughout this paragraph, $\xi < \omega_1$ is a fixed countable ordinal. For $N \in [\mathbb N]$ the \textit{repeated averages} of order $\xi$ are positive finitely supported unit vectors $(\xi^N_k)_{k \in \N} \subseteq \ell_1$ with successive supports, which are defined recursively, by taking arithmetic averages of successive blocks of the averages defined in previous steps. For the exact recursion we refer to \cite[Section~2.3]{SilberXi}. Given $\xi < \omega_1$, $N \in [\N]$, $k \in \N$ and a bounded sequence $(x_j)$ in a Banach space $X$, we define
$$
 R_k^{\xi,N}((x_j))=\sum_{j=1}^\infty\xi_k^N(j)x_j.
$$
Note that $(R_k^{\xi,N}((x_j)))_k$ is then a convex-block subsequence of $(x_j)$. A bounded set $A \subseteq X$ is a \emph{$\xi$-Banach-Saks set} if for every sequence $(x_j)$ in $A$ there is $N\in[\mathbb N]$ such that $(R_k^{\xi,N}((x_j)))_k$ is Ces\`aro convergent. It is a \emph{weak $\xi$-Banach-Saks set} if this is required only for weakly convergent sequences. A Banach space has the (weak) $\xi$-Banach-Saks property when its unit ball has the corresponding property. Note that for $\xi=0$ we get the usual Banach-Saks and weak Banach-Saks notions.

\section{Proof of Theorem \ref{thm:main}} \label{sec:ProofofA}

\subsection{Suitable classes and canonical quantifications}

In  this subsection we define the concept of a suitable class of bounded sets and its canonical quantification. These are inspired by the well-known notion of the Hausdorff measure of noncompactness and include the well-known De Blasi measure of weak noncompactness \cite{DeBlasi} and Kun Tu's measure of super weak noncompactness \cite{Tu}.

Similar approaches were used previously in the literature: the Grothendieck-class measures \cite{KunzeSchluechtermann} and the generalized Hausdorff measures developed in \cite{ChenCheng,ChengEtAl}. However, the classes of sets usually use some kind of a convexity assumption. As we would like to apply this approach to the class of Banach-Saks sets, which are known to not be stable under convex hulls \cite{LopezAbadRuizTradacete}, we need to develop the approach in more generality.

\begin{definition}\label{def:suitcomp}
    A family $\mathscr{I}=(\mathscr{I}(X))_X$ is called a \emph{suitable class} if for every Banach space $X$, $\mathscr{I}(X)$ is a family of bounded subsets of $X$ with the following properties (further $X,Y$ are Banach spaces):
    \begin{enumerate}[(I)]
        \item \label{suit:ideal} \emph{Ideal property.} Every finite subset of $X$ belongs to $\mathscr{I}(X)$.  If $A\subseteq N\in\mathscr{I}(X)$, then $A\in\mathscr{I}(X)$; and if $N_1,N_2\in\mathscr{I}(X)$, then $N_1\cup N_2\in\mathscr{I}(X)$.
        \item \label{suit:sum} \emph{Sum stability.} If $N_1,N_2\in\mathscr{I}(X)$, then $N_1+N_2\in\mathscr{I}(X)$.
        \item \label{suit:operator} \emph{Operator stability.} If $T:X\to Y$ is a bounded linear operator and $N\in\mathscr{I}(X)$, then $T(N)\in\mathscr{I}(Y)$.
        \item \label{suit:ambient} \emph{Independence of the ambient space.} If $X$ is a closed subspace of $Y$ and $A\subseteq X$, then
        $$
           A\in\mathscr{I}(X)\quad\Longleftrightarrow\quad
           A\in\mathscr{I}(Y).
        $$
        \item \label{suit:approx} \emph{Norm-approximation.} If $A\subseteq X$ is  bounded and for every $\varepsilon>0$ there is $N_\varepsilon\in\mathscr{I}(X)$ such that
        $$
           A\subseteq N_\varepsilon+\varepsilon B_X,
        $$
        then $A\in\mathscr{I}(X)$.
    \end{enumerate}
\end{definition}

Having a suitable class, we define its canonical quantification:

\begin{definition}\label{def:canonical-quantification}
For $A\subseteq X$ bounded and a suitable class $\mathscr{I}$, we define the \emph{canonical quantification of $\mathscr{I}$}
\begin{equation}\label{eq:canonical-quantification}
 \rho_{\mathscr{I}}^X(A)
 =\inf\Bigl\{\varepsilon>0:
      A\subseteq N+\varepsilon B_X
      \text{ for some }N\in\mathscr{I}(X)\Bigr\}.
\end{equation}
\end{definition}

In the following proposition we state some properties of canonical quantifications. We leave the routine proof to the reader.

\begin{proposition}\label{prop:canonical-rho}
    The quantity $\rho_{\mathscr{I}}^X$ has the following properties:
    \begin{enumerate}[(a)]
        \item \label{quant:zero} $\rho_{\mathscr{I}}^X(A)=0$ if and only if $A\in\mathscr{I}(X)$.
        \item \label{quant:max} It is monotone, and for bounded $A,B\subseteq X$,
        $$
        \rho_{\mathscr{I}}^X(A\cup B)
        =\max\{\rho_{\mathscr{I}}^X(A),\rho_{\mathscr{I}}^X(B)\}.
        $$
        \item \label{quant:subadd} For bounded $A,B\subseteq X$,
        $$
        \rho_{\mathscr{I}}^X(A+B)
        \leq\rho_{\mathscr{I}}^X(A)+\rho_{\mathscr{I}}^X(B).
        $$
        \item \label{quant:operator} If $T:X\to Y$ is a bounded linear operator, then
        $$
        \rho_{\mathscr{I}}^Y(TA)
          \leq\|T\|\rho_{\mathscr{I}}^X(A).
        $$
        (In particular, $\rho_{\mathscr{I}}^X(tA)=|t|\rho_{\mathscr{I}}^X(A)$ for $t\in\R$).
        \item \label{quant:diam} If $A\neq\varnothing$, then
        $$
        \rho_{\mathscr{I}}^X(A)\leq\operatorname{diam}(A).
        $$
        \item \label{quant:compact} Every relatively compact subset of $X$ belongs to $\mathscr{I}(X)$.
        \item \label{quant:ambient} If $T:X\to Y$ is a linear isometric embedding, then
        $$
         \rho_{\mathscr{I}}^X(A)=0
         \quad\Longleftrightarrow\quad
         \rho_{\mathscr{I}}^Y(TA)=0.
        $$
    \end{enumerate}
\end{proposition}

\begin{remark} \label{rem:canonical-ambient}
    By Proposition~\ref{prop:canonical-rho} \ref{quant:ambient}, for an isometric embedding $T:X\to Y$ and a bounded $A\subseteq X$,
    $$
     \rho_{\mathscr{I}}^{X}(A)=0
     \quad\Longleftrightarrow\quad
     \rho_{\mathscr{I}}^{Y}(TA)=0.
    $$
    Thus vanishing of the canonical quantification is independent of the ambient Banach space. However, this does not mean that the quantifications are independent of the ambient space: the approximating negligible sets may lie outside $T(X)$. This distinction is genuine e.g. for the De Blasi measure of weak noncompactness \cite{AstalaTylli}.
\end{remark}

For notational convenience, from now on we write $\rho_{\mathscr{I}}(A)$ instead of $\rho_{\mathscr{I}}^{X}(A)$ whenever $A$ is viewed as a subset of a specified Banach space $X$. The ambient space is always understood from the context.

\begin{comment}
\begin{proposition} \label{prop:canonical-hausdorff}
    Let $\mathscr{I}$ be a suitable class and let $X$ be a Banach space. For any nonempty bounded sets $A,B\subseteq X$ one has
    \begin{equation}\label{eq:canonical-Hausdorff}
        \bigl|\rho_{\mathscr{I}}(A)-\rho_{\mathscr{I}}(B)\bigr| \le d_H(A,B),
    \end{equation}
    where $d_H$ is the Hausdorff distance induced by the norm of $X$. Furthermore, if $N\in\mathscr{I}(X)$ is nonempty, then
    \begin{equation}\label{eq:canonical-null-invariance}
        \rho_{\mathscr{I}}(A+N)=\rho_{\mathscr{I}}(A).
    \end{equation}
\end{proposition}

\begin{proof}
    Let $\delta > d_H(A,B)$. Then $A\subseteq B+\delta B_X$. Suppose $N \in \mathscr{I}(X)$ and $\varepsilon > 0$ are such that $B\subseteq N+\varepsilon B_X$. Then we have $A\subseteq N+(\varepsilon+\delta)B_X$. Taking infima over admissible $\varepsilon$ and over $\delta>d_H(A,B)$ then gives $\rho_{\mathscr{I}}(A)\le \rho_{\mathscr{I}}(B)+d_H(A,B)$.  By interchanging $A$ and $B$, we get \eqref{eq:canonical-Hausdorff}.

    By Proposition~\ref{prop:canonical-rho}, $\rho_{\mathscr{I}}(A+N)\le\rho_{\mathscr{I}}(A)$. Since $N\ne\varnothing$, we have $A\subseteq(A+N)+(-N)$, and $-N\in\mathscr{I}(X)$ by (I3).  Monotonicity and subadditivity give the opposite inequality.
\end{proof}
\end{comment}

Note that in the following lemma no continuity or measurability assumption for $\Phi$ is needed.

\begin{lemma}\label{lem:measure-concentration}
    Let $\mathscr{I}$ be a suitable class, $X$ a Banach space, and $B\subseteq X$ bounded with $s=\rho_{\mathscr{I}}(B)>0$. Then for every compact space $Q$ and any map $\Phi:B\to Q$ there is $q\in Q$ such that for every neighbourhood $U$ of $q$
        $$
         \rho_{\mathscr{I}}\bigl(\{b\in B:\Phi(b)\in U\}\bigr)=s.
        $$
\end{lemma}

\begin{proof}
    Otherwise, each $q\in Q$ has an open neighbourhood $U_q$ such that $$\rho_{\mathscr{I}}\bigl(\{b\in B:\Phi(b)\in U_q\}\bigr) < s.$$ Choose a finite subcover $U_{q_1},\ldots,U_{q_m}$ of $Q$. Then the sets $\{b\in B:\Phi(b)\in U_{q_i}\}$ cover $B$ and by Proposition~\ref{prop:canonical-rho} we get $\rho_{\mathscr{I}}(B)<s$, a contradiction.
\end{proof}

The following quantitative selection principle is inspired by Saccone's arguments for weakly compact operators (see \cite[Lemma 2.4]{Saccone}).

\begin{lemma}\label{lem:selection}
    Let $\mathscr{I}$ be a suitable class. Let $X,Z$ be Banach spaces, $B \subseteq X^*$ bounded, and $S:X\to Z$ bounded linear operator. Suppose
    $$
     s=\rho_{\mathscr{I}}(B)>0,
     \qquad S^*(B_{Z^*})\in\mathscr{I}(X^*).
    $$
    Then for every $0 < a < s$ and $\tau>0$, there are $x\in B_X$ and $b\in B$ such that
    $$
     \|Sx\|<\tau,\qquad |b(x)|>a.
    $$
\end{lemma}

\begin{proof}
    Assume the conclusion fails and let $M=\sup_{b\in B}\|b\|$. Then clearly $M>0$ as otherwise $\rho_{\mathscr{I}}(B) = 0$. For every $x\in X$ and $b\in B$ we have
    \begin{equation}\label{eq:selection-domination}
     |b(x)|\le a\|x\|+\frac M\tau\|Sx\|.
    \end{equation}
    Indeed, this is clear for $x = 0$. For $x \neq 0$, if $\|Sx\|<\tau\|x\|$ we can use the assumption that the conclusion of this lemma fails to get $|b(x)|\le a\|x\|$. Otherwise, we have $|b(x)|\le M\|x\|\le(M/\tau)\|Sx\|$.

    Equip $X\oplus Z$ with the norm $\norm{(x,z)} = a\|x\|+(M/\tau)\|z\|$. By \eqref{eq:selection-domination} and the Hahn-Banach theorem (applied to the maps $(x,Sx) \mapsto b(x)$ defined on the graph of $S$), for every $b\in B$ there are $x_b^*\in aB_{X^*}$ and $z_b^*\in(M/\tau)B_{Z^*}$ with $b=x_b^*+S^*z_b^*$. Therefore,
    $$
     B\subseteq aB_{X^*}+\frac{M}{\tau}S^*(B_{Z^*}).
    $$
    As $(M/\tau)S^*(B_{Z^*}) \in \mathscr{I}(X^*)$, the definition of $\rho_{\mathscr{I}}$ gives
    $$
     s = \rho_{\mathscr{I}}(B) \le a<s,
    $$
    a contradiction.
\end{proof}

Finally, we give a compact reduction statement for suitable classes. Note that this is a generalization of the compact reduction theorems for weak sequential completeness and Schur property \cite{ANPP} (take $\mathscr{I}$ to be the class of relatively weakly compact sets resp. relatively compact sets), the compact reduction theorem for property (R) \cite{SilberR} (take $\mathscr{I}$ to be the class of relatively super weakly compact sets) or the compact reduction theorem for the weak Banach-Saks property due to Aliaga, Grelier and Procházka which can be found in \cite[Proposition 4.1.]{SilberR} (take $\mathscr{I}$ to be the class of Banach-Saks sets). We will show that these classes $\mathscr{I}$ are indeed suitable in Subsection \ref{subsec:canonical-applications}. 

\begin{lemma} \label{lem:compact-reduction}
    Let $\mathscr{I}$ be a suitable class and let $\mathscr{C}$ be either the class of weakly precompact sets or the class of relatively weakly compact sets. Let $M$ be a complete pointed metric space. If for every compact $K \subseteq M$ containing $0$ it is true that $\mathscr{C}(\F(K)) \subseteq \mathscr{I}(\F(K))$, then $\mathscr{C}(\F(M)) \subseteq \mathscr{I}(\F(M))$.
\end{lemma}

\begin{proof}
    Let $W \in \mathscr{C}(\F(M))$ and fix $\varepsilon>0$. The compact reduction for weakly precompact sets \cite[Theorem~2.3]{ANPP} provides a compact $K \subseteq M$ containing $0$ and a linear (possibly unbounded) map $T:\operatorname{span}(W) \to \F(K)$ and bounded linear operators $T_n: \F(M) \to \F(M)$, $n \in \N$, such that $T_n|_W \rightarrow T|_W$ uniformly, and such that $\|w-Tw\| \le \varepsilon$ for every $w\in W$ (that is, $W \subseteq T(W) + \varepsilon B_{\F(M)}$). By a standard exchange-of-limits argument (see the proof of \cite[Corollary 2.4.]{ANPP}), this implies that $T(W)\in\mathscr C(\F(K))$.

    By the hypothesis, $T(W) \in \mathscr{I}(\F(K))$ and by the independence on the ambient space~\ref{suit:ambient}, $T(W) \in \mathscr{I}(\F(M))$. Since $\varepsilon > 0$ was arbitrary and we have $W \subseteq T(W) + \varepsilon B_{\F(M)}$, norm-approximation property~\ref{suit:approx} gives that $W \in \mathscr{I}(\F(M))$.
\end{proof}

Note that the proof above will work for any subclass $\mathscr{C}$ of the class of weakly precompact sets (in order to apply \cite[Theorem~2.3]{ANPP}) for which it is true that $T(W) \in \mathscr{C}(\F(K))$.

\subsection{Cylindrical potentials}

In this subsection, we will carry out the general construction. For the rest of the section we fix a family $(E_\gamma)_{\gamma \in \Gamma}$ of Banach spaces. For the general construction, no additional assumptions on these spaces are required. However, the specific choices of $E_\gamma$'s as in Theorem \ref{thm:main} will be important later. We set $E = (\bigoplus_{\gamma\in\Gamma}E_\gamma)_{c_0}$ and consider a closed subspace $Y$ of $E$. For a finite set $A \subseteq \Gamma$ we fix the following notation:
\begin{itemize}
    \item $P_A: E \to E$ to be the coordinate projection.
    \item $E_A = P_A (E) = (\bigoplus_{\gamma \in A} E_\gamma)_{c_0}$, with the convention that $E_\varnothing=\{0\}$.
    \item $C \subseteq Y^*$ will be a norm compact convex set containing $0$.
    \item $B_{M(C)}^+=\{\lambda\in M(C): \lambda\ge0,\ \lambda(C)\le1\}$ will be the positive unit ball of Radon measures on $C$. It will be considered with the weak* topology in which it is a compact metrizable space.
\end{itemize}

We recall the smooth cylindrical-function tools from \cite{CuthKalenda} used to realize $\F(C)$ isometrically inside a suitable dual space. Note that a related isometric quotient representation over finite-dimensional convex domains, using integrable vector fields and distributional divergence, was established by C\'uth, Kalenda and Kaplick\'y in \cite[Theorem~1.1]{CuthKalendaKaplicky2017}.

We identify $Y$ with its canonical image in the bidual $Y^{**}$. This gives us a $1$-norming subspace for $Y^*$. Using the notation of \cite[Section~5]{CuthKalenda} we set $\mathscr P=\Cyl_Y(Y^*)$ to be the family of functions on $Y^*$ of the form
$$
 f(y^*) = \varphi \bigl(y^*(y_1),\ldots,y^*(y_d)\bigr), \qquad y_1, \ldots, y_d \in Y, \quad \varphi \in C^\infty(\R^d).
$$
The Fréchet derivative map $Df : Y^* \to Y$ is then well-defined and norm continuous \cite[Lemma~5.1.(i)]{CuthKalenda}. Further, $\mathscr P$ is a unital algebra. Set
$$
 \mathscr D_C=\{Df|_C:f\in\mathscr P\},\qquad  H=\overline{\mathscr D_C}^{\|\cdot\|_\infty} \subseteq C(C,Y) \subseteq C(C,E).
$$

The following lemma is essentially contained in \cite[Section 5]{CuthKalenda}. We include the needed modifications, since the compact convex set $C$ may not have nonempty interior as needed in some of the results in \cite{CuthKalenda}.

\begin{lemma}\label{lem:potentials}
    There is a linear contraction $I:H \to \Lipz(C)$ that satisfies for any $f \in \mathscr{P}$
    $$
     I(Df|_C)=f|_C-f(0).
    $$
    The operator $J = I^*|_{\F(C)}$ satisfies the formula
    $$
     J: \F(C) \longrightarrow H^*, \qquad (J\mu)(h)=\pair{\mu}{Ih}, \qquad h \in H.
    $$
    Further, those operators have the following properties:
    \begin{enumerate}
        \item $I: H \to C(C)$ is compact (that is the same operator but considered into $C(C)$ instead of $\Lipz(C)$).
        \item $J$ is an isometric embedding.
        \item The family $\{f|_C:f\in\mathscr P\}$ is uniformly dense in $C(C)$.
    \end{enumerate}
\end{lemma}

\begin{proof}
    For $f\in\mathscr P$, we can use convexity of $C$ and integration along segments in $C$ to deduce that $f|_C$ is Lipschitz with constant at most $\norm{Df|_C}_\infty$. Further, $f|_C-f(0)$ depends only on $Df|_C$ by convexity of $C$. Thus the formula $I(Df |_C) = f|_C - f(0)$ extends by continuity to a contraction $I:H \to \Lipz(C)$. Writing $R=\max_{x\in C}\|x\|$, the set $I(B_H)$ is bounded in $C(C)$ by $R$ and is equi-Lipschitz. Hence, $I:H\to C(C)$ is compact by the Arzel\`a-Ascoli theorem.

    Clearly, $\|J\|\le1$. Choose $r>R$ and put $B=rB_{Y^*}$. By \cite[Lemma~5.2(c)]{CuthKalenda}, the smooth $Y$-cylindrical functions on $B$ that vanish at $0$ are $1$-norming for $\F(B)$. Moreover, \cite[Lemma~5.1(iv)]{CuthKalenda} yields
    $$
     \|Df|_C\|_\infty\le\|Df|_B\|_\infty
        =\|f|_B\|_{\Lip}\le1
    $$
    for each such $f$ (we can apply \cite[Lemma~5.1(iv)]{CuthKalenda} to $B$ as it has nonempty interior). Because the canonical inclusion $\F(C)\hookrightarrow\F(B)$ is isometric, for every $\mu\in\F(C)$ and $\varepsilon>0$ one can choose such an $f$ satisfying
    $$
     |(J\mu)(Df|_C)|=|\langle\mu,f|_C\rangle|>
       \|\mu\|-\varepsilon.
    $$
    It follows that $J$ is an isometric embedding.

    Finally, the restrictions to $C$ of functions from $\mathscr{P}$ form a unital subalgebra of $C(C)$ by \cite[Lemma~5.2(a)]{CuthKalenda} and they separate points of $C$ because $Y$ separates points of $Y^*$. The Stone-Weierstrass theorem gives the required uniform density.
\end{proof}

The following lemma is a well known result stating that elements of the dual space of the space of vector valued continuous functions are dominated by scalar Radon measures. We include the proof for convenience of the reader.

\begin{lemma}\label{lem:domination}
    Let $K$ be a compact Hausdorff space, let $G$ be a Banach space, and let $\Lambda\in C(K,G)^*$. Then there is a positive Radon measure $\nu$ on $K$ such that $\nu(K)=\|\Lambda\|$ and for any $u \in C(K,G)$
    $$
     |\Lambda(u)|\le\int_K\|u(x)\|\,d\nu(x).
    $$
\end{lemma}

\begin{proof}
Equip $B_{G^*}$ with its weak* topology. It is easy to check that the map
$$
 V:C(K,G)\to C(K\times B_{G^*}),\qquad
 (Vu)(x,g^*)=g^*(u(x)),
$$
is an isometric embedding. Take a Hahn-Banach extension of $\Lambda \circ V^{-1}$ which is, by the scalar Riesz theorem, represented by a signed Radon measure $\rho$ on $K\times B_{G^*}$ of total variation $\|\Lambda\|$. Let $\nu$ be the pushforward of $|\rho|$ under the first coordinate projection. It is a positive Radon measure on $K$, $\nu(K)=\|\Lambda\|$, and we have for any $u \in C(K,G)$
$$
 |\Lambda(u)|=\left|\int g^*(u(x))\,d\rho(x,g^*)\right|
 \le\int\|u(x)\|\,d|\rho|(x,g^*)
 =\int_K\|u(x)\|\,d\nu(x).
$$
\end{proof}

\subsection{The coordinate estimate}

The following lemma concerns compact subsets of $c_0$ sums of Banach spaces. The statement is well-known in the scalar case  (that is when $E_\gamma = \R$ for any $\gamma \in \Gamma$). We include the short proof in the vector valued case for the convenience of the reader.

\begin{lemma}\label{lem:tails}
Let $Q \subseteq E$ be norm compact and let $\theta>0$. Then there is a finite $A \subseteq \Gamma$ such that $\sup_{u\in Q}\|(1-P_A)u\| < \theta$.
\end{lemma}
\begin{proof}
Choose a finite $\theta/3$-net $\{u_1,\ldots,u_s \}$ in $Q$. For each $i \leq s$, we can use density of finitely supported elements in the $c_0$-sum to find a finite set $A_i \subseteq \Gamma$ such that $\|(1-P_{A_i})u_i\|<\theta/3$. Then $A=\bigcup_{i \leq s} A_i$ is finite. Let $u \in Q$ be arbitrary. There exists $i \leq s$ such that $\|u-u_i\|<\theta/3$ and thus $\|(1-P_A)u\|\le\|u-u_i\|+\|(1-P_A)u_i\|<2\theta/3$.
\end{proof}

The following lemmata give a sufficient condition of a bounded subset of $\F(C)$ to not be a $(V^*)$-set. It is based on the ideas of Bourgain \cite{BourgainWeak,BourgainDP} and their later modifications in Lipschitz-free spaces \cite{CDW,KP,SilberR}.

In the following lemma we will consider bounded $E$-valued functions on some set $K$. We will write $\norm{\cdot}_\infty$ for the $\ell_\infty(K,E)$-norm of such functions.

\begin{lemma}\label{lem:coordinate-blocks}
Let $K$ be a set, let $\varnothing = A_0\subseteq A_1\subseteq A_2\subseteq\cdots$ be finite subsets of $\Gamma$ and let $(\theta_k)_{k \in \N}$ be a summable sequence of non-negative numbers. Suppose that $h_k: K\to E$, $k \in \N$, satisfy
$$
 \|h_k\|_\infty \le 1, \qquad \|(1-P_{A_k})h_k\|_\infty\le\theta_k.
$$
Define for $k \in \N$ the functions
\begin{itemize}
    \item $a_k: K \to \R$, $x \mapsto\|P_{A_{k-1}}h_k(x)\|_E$,
    \item $g_k=\prod_{i=1}^k(1-a_i)$ (for notational convenience set $g_0 = 1$).
\end{itemize}
Then, for every $m\in\N$, it holds that
\begin{equation}\label{eq:coordinate-bound}
 \sup_{x\in K}\sup_{\gamma\in\Gamma}
 \sum_{k=1}^m g_{k-1}(x)\|h_k(x)_\gamma\|_{E_\gamma}
 \le 2+\sum_{k=1}^\infty\theta_k.
\end{equation}
Consequently, for any choice of scalars $\alpha_1,\dots,\alpha_m$ satisfying $|\alpha_k|\leq 1$, we have
$$ \left\|\sum_{k=1}^m\alpha_k g_{k-1}h_k \right\|_\infty \leq 2 + \sum_{k=1}^\infty \theta_k.$$
\end{lemma}
\begin{proof}
Fix $x \in K,\gamma \in \Gamma$ and $m \in \N$ as above. In the case that $\gamma \notin A_m$, we get from the assumptions that for any $k \leq m$
$$
\norm{h_k(x)_\gamma}_{E_\gamma} \leq \norm{(1-P_{A_k})h_k}_\infty \leq \theta_k,
$$
and thus
$$
\sum_{k=1}^m g_{k-1} \norm{h_k(x)_\gamma}_{E_\gamma}  \leq \sum_{k=1}^\infty \theta_k.
$$
In the other case let $r \le m$ be the first index with
$\gamma\in A_r$. For $k<r$ we have
$\|h_k(x)_\gamma\|_{E_\gamma}\le\theta_k$ for the same reasons as above. For $k=r$ we have that $\|h_r(x)_\gamma\|_{E_\gamma} \le 1$. For $k>r$, the fact that $\gamma\in A_{k-1}$ implies that $\|h_k(x)_\gamma\|_{E_\gamma} \le a_k(x)$. Finally, we use $0\le g_k\le1$ and $g_{k-1}a_k=g_{k-1}-g_k$ to get
\begin{align*}
 \sum_{k=1}^m g_{k-1}(x)\|h_k(x)_\gamma\|_{E_\gamma}
 &\le \sum_{k<r}\theta_k+g_{r-1}(x)
                      +\sum_{k=r+1}^m g_{k-1}(x)a_k(x)\\
 &=\sum_{k<r}\theta_k+g_{r-1}(x)+g_r(x)-g_m(x)\\
 &\le 2+\sum_{k=1}^\infty \theta_k.
\end{align*}
The last assertion follows by the triangle inequality in each $E_\gamma$ and taking suprema over $\gamma \in \Gamma$ and $x \in K$.
\end{proof}

We fix some more notation. For every $b \in B_{H^*}$ we choose a Hahn-Banach extension $\Lambda_b\in C(C,E)^*$ with $\|\Lambda_b\|=\|b\|$. Lemma~\ref{lem:domination} gives us a dominating scalar measure $\nu_b \in B_{M(C)}^+$ -- for every $u \in C(C,E)$ we have
\begin{equation}\label{eq:field-domination}
 |\Lambda_b(u)|\le\int_C\|u(x)\|\,d\nu_b(x).
\end{equation}
Finally, for a relatively open $U\subseteq B_{M(C)}^+$ and $B \subseteq B_{H^*}$ we set
$$
B_U=\{b\in B:\nu_b\in U\}.
$$

\begin{lemma}\label{lem:cutoff-detection}
Let $W \subseteq B_{\F(C)}$ and put $B=J(W)$. Suppose there are $\nu\in B_{M(C)}^+$ and $\eta>0$ with the following property: For every finite $A\subseteq\Gamma$, every open neighbourhood $U$ of $\nu$ in $B_{M(C)}^+$, and every $\tau>0$, there exist $b\in B_U$ and $h\in\mathscr D_C\cap B_H$ such that
\begin{equation}\label{eq:local-selection}
 |b(h)|>\eta,\qquad
 \|P_Ah\|_{L_1(\nu,E_A)}<\tau,\qquad
 \|Ih\|_\infty<\tau.
\end{equation}
Then there are $(\mu_k) \subseteq W$ and a WUC series $\sum z_k$ in $\Lipz(C)$ such that $|\pair{\mu_k}{z_k}|>\eta/2$ for every $k \in \N$.
\end{lemma}

\begin{proof}
Choose sequences of positive scalars $(\varepsilon_k),(\delta_k),(\theta_k)$ such that
\begin{equation}\label{eq:cutoff-budgets}
 \sum_k\varepsilon_k<\eta/8,\qquad
 \sum_k\delta_k<\eta/8,\qquad \sum_k\theta_k<1.
\end{equation}
We will recursively define the following objects:
\begin{itemize}
    \item An increasing sequence of finite subsets $(A_k)$ of $\Gamma$ with $A_0 = \varnothing$,
    \item Functions $(f_k),(\psi_k) \subseteq \mathscr{P}$ with $f_k(0) = 0$ for every $k \in \N$,
    \item $h_k = D f_k |_C$, $v_k = D(\psi_k f_k)|_C$,
    \item $a_k(x) = \norm{P_{A_{k-1}} h_k(x)}$,
    \item $g_k = \prod_{i=1}^k (1-a_i)$,
    \item $b_k \in B$
\end{itemize}
such that the following properties hold
\begin{align}
 \|h_k\|_\infty&\le1,\qquad |b_k(h_k)|>\eta,
       \qquad\|(1-P_{A_k})h_k\|_\infty<\theta_k,
       \label{eq:cutoff-head}\\
 \int_Ca_k\,d\nu&<\delta_k/2,\qquad
 \int_Ca_i\,d\nu_{b_k}<\delta_i\quad\text{for } i<k,
       \label{eq:cutoff-measures}\\
 \|v_k-g_{k-1}h_k\|_\infty&<\varepsilon_k.
       \label{eq:cutoff-error}
\end{align}

Suppose all the choices from the stages $1,\dots,k-1$ have been made. The function $g_{k-1}$ is continuous and takes values in $[0,1]$. We can use the density of $\mathscr{P}|_C$ in $C(C)$ (Lemma~\ref{lem:potentials} (3)) to find $\psi_k\in\mathscr P$ with
$$
 \|\psi_k|_C-g_{k-1}\|_\infty < \frac{\varepsilon_k}{2}.
$$
Let $L_k=\|D\psi_k|_C\|_\infty<\infty$. The set
$$
 U_k=\left\{\lambda\in B_{M(C)}^+:
          \int_Ca_i\,d\lambda<\delta_i\text{ for every }i<k\right\}
$$
is an open neighbourhood of $\nu$ by \eqref{eq:cutoff-measures} and the induction hypothesis (for $k=1$ we have $U_k = B_{M(C)}^+$). Apply \eqref{eq:local-selection} with $A=A_{k-1}$, $U=U_k$,
and $\tau < \min \{ \frac{\delta_k}{2},\frac{\varepsilon_k}{2(1+L_k)} \}$. This gives $b_k\in B_{U_k}$ and $h_k\in\mathscr D_C\cap B_H$ with
$$
 |b_k(h_k)|>\eta, \qquad
 \|P_{A_{k-1}}h_k\|_{L_1(\nu,E_{A_{k-1}})}<\delta_k/2,\qquad
 \|Ih_k\|_\infty<\frac{\varepsilon_k}{2(1+L_k)}.
$$
The second inequality and the definition of $a_k$ gives $\int_Ca_k\,d\nu<\delta_k/2$; and $b_k \in B_{U_k}$ gives
the remaining inequalities of \eqref{eq:cutoff-measures}.

Since $h_k \in \mathscr{D}_C$ we can choose a function $f_k \in \mathscr{P}$ such that $h_k = Df_k|_C$. Subtracting $f_k(0)$, we can make sure that $f_k|_C=Ih_k$ and $f_k(0)=0$. The product rule yields
$$
 v_k=(\psi_k|_C)h_k+(f_k|_C)D\psi_k|_C\in\mathscr D_C
$$
and
$$
 \|v_k-g_{k-1}h_k\|_\infty
 \le\|\psi_k|_C-g_{k-1}\|_\infty\|h_k\|_\infty
       +L_k\|Ih_k\|_\infty<\varepsilon_k.
$$
As the set $h_k(C)$ is compact, we can use Lemma~\ref{lem:tails} to find a finite $A_k\supseteq A_{k-1}$ satisfying $\|(1-P_{A_k})h_k\|_\infty<\theta_k$. This finishes the recursive construction and the proofs of properties (\ref{eq:cutoff-head},\ref{eq:cutoff-measures},\ref{eq:cutoff-error}).

Put $z_k=Iv_k=(\psi_kf_k)|_C\in\Lipz(C)$. Lemma~\ref{lem:coordinate-blocks} and \eqref{eq:cutoff-error} give for any $|\alpha_i|\le1$, $i=1,\dots,m$,
\begin{equation}\label{eq:cutoff-wuc}
 \left\|\sum_{k=1}^m\alpha_kz_k\right\|_{\Lip}
 \le\left\|\sum_{k=1}^m\alpha_kv_k\right\|_\infty
 \le2+\sum_{k=1}^\infty \theta_k+\sum_{k=1}^\infty \varepsilon_k.
\end{equation}
Hence, $\sum z_k$ is WUC. As $b_k \in B_{U_k}$, there is $\mu_k \in W$ such that $b_k = J \mu_k$.

Finally, we get
\begin{align*}
 |\pair{\mu_k}{z_k}|
 &=|b_k(v_k)|\\
 &\ge |b_k(h_k)|
       -|\Lambda_{b_k}((1-g_{k-1})h_k)|
       -|\Lambda_{b_k}(v_k-g_{k-1}h_k)|\\
 &>\eta-\sum_{i<k}\int_C a_i \norm{h_k}_\infty \,d\nu_{b_k}-\varepsilon_k\\
 &>\eta-\sum_{i=1}^\infty \delta_i-\sum_{i=1}^\infty \varepsilon_i>\eta/2.
\end{align*}
For the third inequality, we used \eqref{eq:cutoff-head} for the first term, the inequality $0\le1-g_{k-1}\le\sum_{i<k}a_i$ for the second term and \eqref{eq:cutoff-error} for the third term. For the fourth inequality, we used $\norm{h_k}_\infty \leq 1$ and \eqref{eq:cutoff-measures} for the second term.
\end{proof}

We now have all we need to prove the main abstract theorem of this section.

\begin{theorem}\label{thm:suitcomp}

Let $\mathscr{I}$ be a suitable class, $E=(\bigoplus_{\gamma\in\Gamma}E_\gamma)_{c_0}$, $Y\subseteq E$ be closed, and $C\subseteq Y^*$ be norm compact convex set with $0\in C$. Assume that $E_\gamma$ is Asplund for every $\gamma\in\Gamma$ and that, for every finite $A\subseteq\Gamma$ and every $\nu\in B_{M(C)}^+$,
\begin{equation}\label{eq:suitable-block-assumption}
 B_{L_2(\nu,E_A^*)}\in\mathscr{I}\bigl(L_2(\nu,E_A^*)\bigr).
\end{equation}
Then every bounded $(V^*)$-set $W\subseteq\F(C)$ belongs to $\mathscr{I}(\F(C))$.
\end{theorem}

\begin{proof}
By scaling, it suffices to consider $W\subseteq B_{\F(C)}$. Suppose that $W\notin\mathscr{I}(\F(C))$. Consider the isometric embedding $J:\F(C)\to H^*$ from Lemma~\ref{lem:potentials}. By Proposition~\ref{prop:canonical-rho}~\ref{quant:ambient} there exists $s > 0$ such that $B:=J(W)\subseteq B_{H^*}$ satisfies $\rho_{\mathscr{I}}(B) = s$. For each $b\in B$, choose $\nu_b\in B_{M(C)}^+$ as in \eqref{eq:field-domination}. Lemma~\ref{lem:measure-concentration} (applied to the compact space $Q = B_{M(C)}^+$ and the map $\Phi: b \mapsto \nu_b$) then gives $\nu\in B_{M(C)}^+$ such that for any $U$ neighbourhood of $\nu$ and $B_U = \{b\in B:\nu_b\in U\}$ we have
\begin{equation}\label{eq:constant-sigma}
 \rho_{\mathscr{I}}(B_U)=s.
\end{equation}

We will check that the assumptions of Lemma~\ref{lem:cutoff-detection} are satisfied. Fix a finite $A\subseteq\Gamma$, a neighbourhood $U$ of $\nu$,
and $\tau>0$.  Put $Z_A=L_2(\nu,E_A)$ and define
\begin{align*}
    &U_A:H \to Z_A, &U_Ah &= P_Ah \\
    &S_A:H\to Z_A\oplus_\infty C(C), &S_Ah &=(U_Ah,Ih).
\end{align*}
Since each $E_\gamma$ is Asplund, its dual $E_\gamma^*$ has the Radon-Nikod\'ym property; see \cite{StegallAsplund}. The space $E_A^*=\bigl(\bigoplus_{\gamma\in A}E_\gamma^*\bigr)_{\ell_1}$, being a finite direct sum of such spaces, has the Radon-Nikod\'ym property as well. The Bochner duality then identifies $Z_A^*=L_2(\nu,E_A)^*$ isometrically with $L_2(\nu,E_A^*)$ (see Remark~\ref{rem:bochner-duality}). Consequently, \eqref{eq:suitable-block-assumption} and \ref{suit:operator} give $U_A^*(B_{Z_A^*})\in\mathscr{I}(H^*)$. Since $I:H\to C(C)$ is compact, Schauder's theorem and Proposition~\ref{prop:canonical-rho}~\ref{quant:compact} yield $I^*(B_{C(C)^*})\in\mathscr{I}(H^*)$. Moreover, since $(Z_A\oplus_\infty C(C))^* = Z_A^* \oplus_1 C(C)^*$, we get 
$$
 S_A^*\bigl(B_{(Z_A\oplus_\infty C(C))^*}\bigr)
 \subseteq U_A^*(B_{Z_A^*})+I^*(B_{C(C)^*}).
$$
By \ref{suit:ideal} and \ref{suit:sum} we have that $S_A^*\bigl(B_{(Z_A\oplus_\infty C(C))^*}\bigr) \in \mathscr{I}(H^*)$. Choose $a=s/2$ and apply Lemma~\ref{lem:selection} to $B_U$ and $S_A$ with $\tau/2$ instead of $\tau$ to get $u\in B_H$ and $b\in B_U$ such that $|b(u)|>s/2$ and $\|S_Au\|<\tau/2$. Using density of $\mathscr D_C\cap B_H$ in $B_H$, we can choose $h\in\mathscr D_C\cap B_H$ with $|b(h)|>s/4$ and $\|S_Ah\|<\tau$. Since $\nu(C)\le1$, H\"older's inequality gives that the $L_1$-norm is dominated by the $L_2$-norm, and hence
$$
 \|P_Ah\|_{L_1(\nu,E_A)}<\tau,\qquad \|Ih\|_\infty<\tau.
$$
The hypotheses of Lemma~\ref{lem:cutoff-detection} therefore hold with $\eta=s/4$. It supplies a WUC series that witnesses that $W$ is not a $(V^*)$-set.
\end{proof}

\begin{remark} \label{rem:bochner-duality}
    Recall that a Banach space $G$ is Asplund if and only if $G^*$ has the Radon-Nikod\'ym property \cite{StegallAsplund}. In particular, if $E_A$ is Asplund, then the canonical integration map
    $$
     L_2(\nu,E_A^*)\longrightarrow L_2(\nu,E_A)^*,\qquad      g\longmapsto\left(f\longmapsto\int_C\langle g(t),f(t)\rangle\,d\nu(t)\right)
    $$
    is an isometric isomorphism; see, for example, \cite[Chapter~IV, Section~1]{DiestelUhl}. In all applications considered in this paper, the spaces $E_A$ are reflexive and thus Asplund and the above Bochner duality applies.
\end{remark}

\subsection{Canonical quantifications in the main applications}\label{subsec:canonical-applications}

In this subsection we verify that the classes used in the main results are suitable in the sense of Definition~\ref{def:suitcomp}, and hence give rise to a canonical quantification. In the case of relative weak compactness and relative super weak compactness this is well-known (see e.g. \cite[Fact 1.6.]{AliagaPerneckaQuero}). Moreover, their canonical quantifications are precisely the following measures used in the literature:

\begin{definition} \label{def:measures}
For a bounded set $A\subseteq X$ we define
\begin{itemize}
    \item The De Blasi measure of weak noncompactness \cite{DeBlasi}
    $$\beta(A)=\inf\bigl\{\varepsilon>0:\ A\subseteq K+\varepsilon B_X, K\subseteq X\text{ relatively weakly compact}\bigr\},$$
    \item and Kun Tu's measure of super weak noncompactness \cite{Tu}
    $$\sigma(A)=\inf\bigl\{\varepsilon>0:\ A\subseteq K+\varepsilon B_X, K\subseteq X\text{ relatively super weakly compact}\bigr\}.$$
\end{itemize}
\end{definition}

The situation is more complicated for the Banach-Saks properties. However, some quantitative results are known (for the classical Banach-Saks properties see \cite{BKS} and for properties of higher orders see \cite{SilberXi}).

We first recall the classical quantities related to convergence and Ces\`aro summability: for a sequence $(y_n)$ in a Banach space set
$$
  \operatorname{ca}((y_n))=\inf_{r\in\mathbb N}
       \sup_{k,l\ge r}\|y_k-y_l\|,
 \qquad
 \operatorname{cca}((y_n))=
       \operatorname{ca} \left(\left(\frac1n\sum_{k=1}^n y_k\right)_n \right).
$$
It readily follows that both quantities $\operatorname{ca}$ and $\operatorname{cca}$ are subadditive, and that $\operatorname{ca}((y_n)) = 0$ if and only if the sequence $(y_n)$ is Cauchy (and thus convergent as we are in a Banach space), and that $\operatorname{cca}((y_n)) = 0$ if and only if the sequence $(y_n)$ is Ces\`aro summable.

For each countable ordinal $\xi$, consider the following stabilized quantification (recall that the repeated averages are defined in Subsection~\ref{sec:xi-BS}). For a bounded $A \subseteq X$ set
\begin{equation}\label{eq:xi-quant}
 \rho_\xi(A)=\operatorname{bs}^{s}_\xi(A)
  =\sup_{(x_j)\subseteq A}\ \sup_{M\in[\mathbb N]}
       \inf_{N\in[M]}\operatorname{cca}
                    \bigl(R_k^{\xi,N}((x_j))\bigr)_{k=1}^\infty.
\end{equation}
Note that this is the version of the quantification which measures whether every sequence in $A$ has a subsequence whose every further subsequence is $\xi$-Ces\`aro summable. It is much more suitable for our purposes than the (perhaps more natural) quantity $\bs_\xi$ also introduced in \cite{SilberXi} which measures whether every sequence in $A$ has a $\xi$-Ces\`aro summable subsequence. The following results can be found in \cite[Propositions~4.5 and~4.6]{SilberXi}:
\begin{enumerate}[(i)]
\item $\rho_\xi(A)=0$ if and only if $A$ is a $\xi$-Banach-Saks set;
\item if $A$ is a $\xi$-Banach-Saks set, then for every sequence  $(x_j)$ in $A$ and every $M\in[\mathbb N]$ there is $L\in[M]$  such that $(R_k^{\xi,P}((x_j)))_k$ is Ces\`aro convergent for every $P\in[L]$;
\item $A$ is a $\xi$-Banach-Saks set if and only if it is relatively weakly compact and a weak $\xi$-Banach-Saks set.
\end{enumerate}

\begin{proposition} \label{prop:suitablexi}
    The class $\mathscr{I}_\xi$ of $\xi$-Banach-Saks sets is suitable.
\end{proposition}

\begin{proof}
    All of the properties but the sum stability and norm approximation are straightforward. Further, we fix a Banach space $X$.

    Let us prove the sum stability. We will actually show more, namely that for any bounded set $A \subseteq X$ and any $N \in \mathscr{I}_\xi(X)$ we have $\rho_\xi(A+N) \leq \rho_\xi(A)$. Let $(z_j) \subseteq A + N$ be arbitrary. Write $z_j=x_j+y_j$ with $x_j\in A$ and $y_j\in N$. By (ii) above, as $N \in \mathscr{I}_\xi(X)$, given $M\in[\mathbb N]$ we can find $L\in[M]$ such that $\operatorname{cca}(R_k^{\xi,P}((y_j))) = 0$ for every $P\in[L]$. By the definition of $\rho_\xi(A)$, for every $\varepsilon > 0$ we can find $P \in [L]$ such that $\operatorname{cca}(R_k^{\xi,P}((x_j)))\le\rho_\xi(A)+\varepsilon$. Hence,
    $$
    \operatorname{cca}(R_k^{\xi,P}((z_j)))
       \le \operatorname{cca}(R_k^{\xi,P}((y_j))) + \operatorname{cca}(R_k^{\xi,P}((x_j)))
       \le\rho_\xi(A)+\varepsilon.
    $$
    As $(z_j) \subseteq A + N$, $M \in [\N]$ and $\varepsilon > 0$ were arbitrary, we are done.

    Now let us prove norm approximation. Suppose that $A \subseteq X$ is bounded and for every $\varepsilon > 0$ there exists $N_\varepsilon \in \mathscr{I}_\xi(X)$ such that $A \subseteq N_\varepsilon + \varepsilon B_X$. Then by the above we have
    $$
    \rho_\xi(A) \leq \rho_\xi(N_\varepsilon + \varepsilon B_X) \leq \rho_\xi(\varepsilon B_X) \leq  \operatorname{diam}(\varepsilon B_X) = 2 \varepsilon.
    $$
    Since $\varepsilon > 0$ was arbitrary, $\rho_\xi(A) = 0$ and we are done.
\end{proof}

Let us remark here that one can actually show that the quantity $\rho_\xi$ is subadditive, i.e. that $\rho_\xi(A+B) \leq \rho_\xi(A) + \rho_\xi(B)$ for every bounded $A,B$. This would require the use of Galvin-Prikry theorem and is not needed for the purposes of this paper, so we will make do with the restricted version when one of the sets is in $\mathscr{I}_\xi$ as in the proof above.

Hence, as the class $\mathscr{I}_\xi$ is suitable, it has a canonical quantification $\rho_{\mathscr{I}_\xi}$. This gives a different quantification of $\xi$-Banach-Saks sets than the quantities $\rho_\xi = \bs_\xi^s$ and $\bs_\xi$ defined in \cite{SilberXi}. One readily shows that $\rho_\xi(A) \leq 2 \rho_{\mathscr{I}_\xi}(A)$ for any bounded $A$ and that the constant $2$ is attained e.g. when $A$ is the canonical basis of $\ell_1$. It might be an interesting idea for further research to investigate the relationship of these quantities in more detail.

We are now ready to proceed with the proof of the main theorem.

\subsection{The proof}

\begin{proof}[Proof of Theorem~\ref{thm:main}]

Note that for any Banach space $Z$ such that $L_2([0,1],Z)$ has the $\xi$-Banach-Saks property we have that $L_2(\lambda,Z)$ has the $\xi$-Banach-Saks property for any positive Radon measure $\lambda$ defined on a compact metrizable space (indeed, the measure representation in \cite[Remark~9.7.4.]{Bogachev} gives, by normalized pullback, a linear isometric embedding of $L_2(\lambda,Z)$ into $L_2([0,1],Z)$ for every finite positive Radon measure $\lambda$ defined on a compact metrizable space). Hence, for (c) we can further assume that $L_2(\lambda,E_\gamma^*)$ has the $\xi$-Banach-Saks property for every $\gamma \in \Gamma$ and every such $\lambda$.

We may without loss of generality assume that $Y$ is a closed subspace of $E$ and that $M$ is a closed subset of $Y^*$ that contains $0$.

In each of the cases (a), (b) and (c), let $\mathscr{I}$ be the suitable class of relatively weakly compact sets, relatively super weakly compact sets and $\xi$-Banach-Saks sets, respectively. Suitability of the first two classes is well known, suitability of the class of $\xi$-Banach-Saks sets is proved in Proposition \ref{prop:suitablexi}.

We now verify the hypotheses of Theorem~\ref{thm:suitcomp}. In cases (a) and (b), each $E_\gamma$ is reflexive and thus Asplund. By stability of reflexivity and superreflexivity under duality and Bochner $L_2$-spaces, the unit ball of $L_2(\nu,E_\gamma^*)$ belongs to $\mathscr{I}$ for every finite positive Radon measure $\nu$ defined on a compact metrizable space. In case (c), the unit ball of $L_2(\nu,E_\gamma^*)$ belongs to $\mathscr{I}$ by the hypothesis. Applying it to a one-point probability space we get that $B_{E_\gamma^*}$ is a $\xi$-Banach-Saks set and it is therefore relatively weakly compact (see e.g. \cite[Proposition~4.5]{SilberXi}). Thus, $E_\gamma^*$ and $E_\gamma$ are reflexive, and $E_\gamma$ is Asplund as required.

Let $A\subseteq\Gamma$ be finite. For each $\gamma\in A$, let $\iota_\gamma:L_2(\nu,E_\gamma^*)\to L_2(\nu,E_A^*)$ be the coordinate embedding. Since $E_A^*$ is a finite $\ell_1$-sum of $E_\gamma^*$, $\gamma \in A$, each coordinate of an element of $B_{L_2(\nu,E_A^*)}$ has the $L_2$-norm at most one. Hence,
$$
 B_{L_2(\nu,E_A^*)}
 \subseteq
 \sum_{\gamma\in A}\iota_\gamma
       \bigl(B_{L_2(\nu,E_\gamma^*)}\bigr)
$$
and $B_{L_2(\nu,E_A^*)} \in \mathscr{I}$ by ideal property \ref{suit:ideal}, sum stability \ref{suit:sum} and operator stability \ref{suit:operator}.

Now, let $K\subseteq M$ be compact with $0 \in K$, and put $C=\overline{\operatorname{co}}K$. The set $C$ is compact and convex. Theorem~\ref{thm:suitcomp} gives that every bounded $(V^*)$-set in $\F(C)$ belongs to $\mathscr{I} (F(C))$. The same conclusion thus holds in $\F(K)$ by independence of $\mathscr{I}$ on the ambient space \ref{suit:ambient} (note that being a $(V^*)$-set is a property that is preserved when enlarging the ambient space, it is the other direction, that is passing to a smaller ambient space, that does not work in general). In case (a), taking $K=M$ when $M$ is compact proves property $(V^*)$. As every weakly precompact subset $W$ of a Banach space $X$ is a $(V^*)$-set, it follows that for every compact $K \subseteq M$ containing $0$, every weakly precompact subset of $\F(K)$ belongs to $\mathscr{I}(\F(K))$. Lemma~\ref{lem:compact-reduction}, applied with the class $\mathscr{C}$ being the weakly precompact sets, gives the same conclusion in $\F(M)$.

In case (a), this is the characterization of weak sequential completeness recalled in Subsection~\ref{subsec:weak-prelim}. In case (b), it is the definition of property $(R)$. In case (c), the range of every weakly convergent sequence is weakly precompact and hence is a $\xi$-Banach-Saks set. This gives the weak $\xi$-Banach-Saks property.
\end{proof}

\section{A Schur space whose Lipschitz-free space fails (R)}

We begin by fixing some notation for this section. We set $\T=\bigcup_{d\ge1}\{0,1\}^d$ to be the (unrooted) dyadic tree. If $s,t \in \T \cup \{\varnothing\}$, we write $s \frown t$ for their concatenation. We say that $s \in \T \cup \{\varnothing\}$ is an initial segment of $t \in \T \cup \{\varnothing\}$ (written $s\preceq t$) if $t = s \frown r$ for some $r \in \T \cup \{\varnothing\}$. In this case we say that $r$ is a terminal segment of $t$. For $0\le d\le |t|$, the notation $t|_d$ denotes the initial segment of $t$ of length $d$. We write $0^j$ for the element of $\{0,1\}^j$ formed by $j$-many zeroes. We consider $\T$ to be partially ordered by $\preceq$.

The following lemma is a sufficient condition for a Banach space to fail property (R). The proof is standard but we include it for the convenience of the reader.

\begin{lemma}\label{lem:arrays}
Let $Z$ be a Banach space. Suppose that $z_{n,j}\in B_Z$, $n\ge2$, $j\le n$, satisfy for every $z^* \in Z^*$
\begin{equation}\label{eq:arrayweaknull}
 \max_{j\le n}|z^*(z_{n,j})| \overset{n}{\longrightarrow} 0    
\end{equation}
and suppose that there is $\alpha>0$ such that for every $n \ge 2$ and $a_1,\ldots,a_n\in\R$ we have
\begin{equation}\label{eq:arraylower}
 \norm{\sum_{j=1}^n a_jz_{n,j}}
 \ge\alpha\sum_{j=1}^n|a_j|.
\end{equation}
Then $\{0\}\cup\{z_{n,j}:n\ge2,\ j\le n\}$ is weakly compact but not
super weakly compact. In particular, $Z$ fails $(R)$.
\end{lemma}

\begin{proof}
Note that it follows from (\ref{eq:arrayweaknull}) that the set $\{z_{n,j}: n \geq 2, j \leq n\}$ (respectively its row-by-row enumeration) is a weakly null sequence, so adjoining zero gives a weakly compact set which we will denote by $K$. Fix a free ultrafilter $\U$ on $\N$. For each $j\in\N$ set $w_{n,j}=z_{n,j}$ if $n\ge\max\{2,j\}$ and $w_{n,j}=0$ otherwise, and put $u_j=[(w_{n,j})_n]_{\U}\in K_{\U}$. For any $m \in \N$ and scalars $a_1,\ldots,a_m$, we can apply \eqref{eq:arraylower} and pass to the ultralimit over $\U$ to get
$$
 \norm{\sum_{j=1}^m a_ju_j}
 \ge \alpha\sum_{j=1}^m|a_j|.
$$
The other inequality follows from the triangle inequality. Hence, $(u_j) \subseteq K_\U$ is a sequence equivalent to the canonical basis of $\ell_1$ and $K_\U$ is not relatively weakly compact. It follows that $K$ is not super weakly compact.
\end{proof}

\subsection{The Talagrand space and random finite arrays}\label{sec:Schur}

Let $E$ be the completion of $c_{00}(\T)$ in the norm
\begin{equation}\label{eq:E-norm}
 \norm{z}_E=\sup_{d\ge1}
 \left(\sum_{s\in\{0,1\}^d}
       \sup_{t\succeq s}|z(t)|^2\right)^{1/2}.
\end{equation}
This is Talagrand's space \cite{Talagrand}. It is immediate that the coordinate vectors, denoted further by $(e_t)_{t \in \T}$, form a normalized $1$-unconditional basis of $E$. The dual space $X=E^*$ is a separable Schur space \cite[Corollary~2]{Talagrand}. The basis of $E$ is shrinking (this can be verified directly, or it follows from separability of $E^*$ and \cite[Theorem 3.3.1.]{AlbiacKalton}), so the biorthogonal functionals $(e_t^*)_{t\in\T}$ form a normalized $1$-unconditional basis of $X$.

\begin{lemma}\label{lem:tree}
\begin{enumerate}[$(i)$]
\item If $t_1,\dots,t_k$ are distinct nodes in a chain in $\T$, then for every scalars $a_1, \dots, a_k$ we have
$$
 \norm{\sum_{j=1}^k a_je_{t_j}^*}_X=\sum_{j=1}^k|a_j|.
$$
\item If for $t_1,\dots,t_k \in \T$ there exists $d \in \N$ with $d \leq \min_i |t_i|$ such that $t_i|_d$, $i \leq k$, are pairwise distinct, then for every scalars $a_1, \dots, a_k$ we have
$$
 \norm{\sum_{i=1}^k a_ie_{t_i}^*}_X = \left(\sum_{i=1}^k|a_i|^2\right)^{1/2}.
$$
\end{enumerate}
\end{lemma}
\begin{proof}
We begin with proving (i). Fix scalars $a_1,\dots,a_k$. Put $x = \sum_{j=1}^k a_j e_{t_j}^* \in X$ and $z = \sum_{j=1}^k \sgn(a_j)e_{t_j}\in E$. It follows easily from (\ref{eq:E-norm}) and the assumption that $z$ is supported on a chain that for every $d \in \N$ there is at most one $s \in \{0,1\}^d$ such that $\sup_{t \succeq s} |z(t)| \neq 0$. Hence, $\norm{z}_E \leq 1$. As $x(z) = \sum_{j=1}^k |a_j|$ we get the nontrivial inequality of (i). The other inequality is just the triangle inequality.

For (ii), let $x = \sum_{j=1}^k a_j e_{t_j}^* \in X$ and pick arbitrary $z \in B_E$. It follows from (\ref{eq:E-norm}) that
$$1 \geq \norm{z}_E \geq \left(\sum_{s \in \{0,1\}^d} \sup_{t \succeq s} |z(t)|^2 \right)^{1/2} \geq \left( \sum_{i=1}^k |z(t_i)|^2 \right)^{1/2}.$$
Hence, by Cauchy-Schwarz
$$|x(z)| \leq \sum_{i=1}^k |a_i| \ |z(t_i)| \leq \left( \sum_{i=1}^k |a_i|^2 \right)^{1/2} \left( \sum_{i=1}^k |z(t_i)|^2 \right)^{1/2} \leq  \left( \sum_{i=1}^k |a_i|^2 \right)^{1/2}.$$
The other inequality is immediate if $x = 0$ and for nonzero $x$ it follows by evaluating $x$ in $z = \sum_{i=1}^k \frac{a_i}{\norm{(a_j)_{j=1}^k}_{\ell_2^k}} e_{t_i} \in B_E$.
\end{proof}

We need to fix some further notation. We will denote by $p$ the Lebesgue measure on $[0,1]$. For $n \ge 2$ put $m_n=n^2$. Choose independent uniformly distributed random variables
$$U_n:[0,1]\to\{0,1\}^{m_n}.$$
Define for $n \geq 2$, $j \leq n$ and $t \in [0,1]$
\begin{equation}\label{eq:functions}
 f_{n,j}(t)=e^*_{\,U_n(t)\frown0^j}.
\end{equation}
Clearly, $\norm{f_{n,j}(t)}_X = 1$ for any $j \leq n$ and any $t \in [0,1]$. Further, for fixed $n \in \N$ and $t \in [0,1]$ the sequence $(f_{n,j}(t))_{j=1}^n$ is supported on a chain.

We will now show using Lemma \ref{lem:arrays} that the array $(f_{n,j})_{j \leq n}$ can serve as a witness of failure of property (R) in $L_1([0,1],X)$.

\begin{proposition}\label{prop:weak-null}
The array $(f_{n,j})_{j \leq n} \subseteq L_1([0,1],X)$ satisfies the assumptions of Lemma~\ref{lem:arrays}.
\end{proposition}
\begin{proof}
The inequality (\ref{eq:arraylower}) follows pointwise from Lemma~\ref{lem:tree}(i) and the fact that the sequence $(f_{n,j}(t))_{j=1}^n$ is supported on a chain. Hence, it holds also in the $L_1([0,1],X)$-norm as we are working on a probability space.

Fix $d \in \N$ and choose distinct $n_1,\dots,n_N$ with $m_{n_i}\ge d$ for every $i \leq N$. For $i \leq N$ choose $j_i\le n_i$, and $\theta_i \in \{\pm1\}$. We will show that
\begin{equation}\label{eq:average}
 \norm{\frac1N\sum_{i=1}^N\theta_i f_{n_i,j_i}}_{L_1([0,1],X)}
 \le N^{-1/2}+\binom N2 2^{-d}.
\end{equation}
Indeed, note that $U_{n_i}|_d$ are independent and uniformly distributed on $\{0,1\}^d$. Set
$$S = \{t \in [0,1]: U_{n_i}|_d(t), \ i \leq N, \text{ are all distinct}\}$$
then $p([0,1] \setminus S) \leq \binom{N}{2} 2^{-d}$. For $t \in S$ we have by Lemma~\ref{lem:tree}(ii) that
$$
 \norm{\frac{1}{N} \sum_{i=1}^N \theta_i f_{n_i,j_i}(t)}_X \leq N^{-1/2}.
$$
For $t \in [0,1] \setminus S$, we have
$$
 \norm{\frac{1}{N} \sum_{i=1}^N \theta_i f_{n_i,j_i}(t)}_X \leq 1.
$$
Hence, (\ref{eq:average}) follows.

Suppose, for a contradiction, that (\ref{eq:arrayweaknull}) was false. Then we can find a norm-one functional $F\in L_1([0,1],X)^*$, $\varepsilon>0$, an infinite set $M \subseteq \N$, and $j(n) \le n$ for every $n \in M$ such that $|F(f_{n,j(n)})|\ge\varepsilon$. Choose $N \in \N$ with $N^{-1/2}<\varepsilon/2$ and $d \in \N$ with $\binom{N}{2} 2^{-d}<\varepsilon/2$. Find distinct $n_1,\dots,n_N \in M$ such that $m_{n_i} \ge d$ for every $i \leq N$. But then
$$
 \norm{\frac1N\sum_{i=1}^N \operatorname{sign} (F(f_{n_i,j(n_i)})) f_{n_i,j(n_i)}}_{L_1([0,1],X)} \ge \varepsilon > N^{-1/2} + \binom{N}{2}2^{-d},
$$
contradicting (\ref{eq:average}).
\end{proof}

Recall that the Schur property implies property (R) \cite[Examples 2.3.]{SilberR}. The following thus gives that property (R) does not pass to Bochner $L_1$ spaces.

\begin{corollary}\label{cor:Lone}
There exists a Schur dual space $X$ with unconditional basis such that $L_1([0,1],X)$ does not have property (R).
\end{corollary}

\begin{proof}
This follows immediately from Lemma \ref{lem:arrays} and Proposition \ref{prop:weak-null}.
\end{proof}

\subsection{The counterexample in the free space}\label{sec:free}

We now show that for the Banach space $X$ from the previous subsection, the Lipschitz-free space $\F(X)$ fails property (R) as well. We will use the representation theorem for Lipschitz-free spaces as quotients of Bochner $L_1$ spaces from \cite{CuthKalenda}. We retain the notation from the previous subsection.

For $n \geq 2$, $u \in \{0,1\}^{m_n}$ and signs $\varepsilon=(\varepsilon_1,\ldots,\varepsilon_n)\in\{\pm 1\}^n$, put
$$
 \ell_{n,u,\varepsilon} = \sum_{j=1}^n \varepsilon_j e_{u\frown0^j} \in E \subseteq X^*.
$$
Note that $\ell_{n,u,\varepsilon}$ is supported on a chain in $\T$ and has coefficients of modulus one. By Lemma~\ref{lem:tree}(i), the vectors $(e^*_{u\frown 0^j})_{j=1}^n$ span an isometric copy of $\ell_1^n$ in $X$. Since the coordinate projection onto their span is contractive by $1$-unconditionality, we get that the biorthogonal vectors $(e_{u\frown 0^j})_{j=1}^n$ span an isometric copy of $\ell_\infty^n$ in $E$. Hence,
\begin{equation}\label{eq:row-functional}
  \norm{\ell_{n,u,\varepsilon}}
  = \max_{1\le j\le n} |\varepsilon_j| = 1.
\end{equation}

\begin{theorem}\label{thm:free}
The Lipschitz-free space $\F(X)$ fails property (R). More precisely, for every $\alpha \in (0,1)$ there are vectors $\mu_{n,j}\in B_{\mathcal F(X)}$, $n\ge2$, $j\le n$ whose row-by-row enumeration is weakly null and such that for every choice of scalars $a_1,\dots,a_n$ we have
\begin{equation}\label{eq:free-row}
 \alpha\sum_{j=1}^n|a_j|
 \le\norm{\sum_{j=1}^n a_j\mu_{n,j}}_{\mathcal F(X)}
 \le\sum_{j=1}^n|a_j|.
\end{equation}
Consequently, $\{0\}\cup\{\mu_{n,j}:n\ge2,\ j\le n\}$ is weakly compact but not super weakly compact.
\end{theorem}

Before we get to the precise proof let us briefly sketch the main idea. By Lemma~\ref{lem:arrays}, it suffices to construct a weakly null array $(\mu_{n,j})$ in $\F(X)$ whose rows satisfy a uniform lower $\ell_1$ estimate. We start with the array $(f_{n,j})$ from Proposition~\ref{prop:weak-null}, which already has both properties in $L_1([0,1],X)$. We then choose a non-degenerate Gaussian measure $\Gamma$ on $X$ and use a single Gaussian coordinate to realize the same array in $L_1(\Gamma,X)$ by an isometric pullback. The quotient map from \cite[Theorem~B]{CuthKalenda} then sends this array into $\F(X)$ and preserves weak nullness. The main hard point is to make sure that its images still satisfy a uniform lower $\ell_1$ estimate.

To prove the lower estimate, fix a row $n \in \N$ and a choice of signs. For each fixed $t\in[0,1]$, the values $f_{n,1}(t),\ldots,f_{n,n}(t)$ are coordinate vectors indexed by a single chain, so we can find a testing functional in $E$ that witnesses the lower $\ell_1$ estimate as in Lemma \ref{lem:tree} (i). The difficulty is that the chain depends on $t$, while the quotient map $S: L_1(\Gamma,X) \to \F(X)$ from \cite[Theorem~B]{CuthKalenda} is given for $g \in L_1(\Gamma,X)$ and $\varphi \in \Lip_0(X)$ by the formula
$$
  \langle Sg,\varphi\rangle
  = \int_X D\varphi(x)[g(x)]\,d\Gamma(x).
$$
Thus we need one function $\varphi \in \Lip_0(X)$ whose directional
derivatives test the entire row. We overcome this by using two types of coordinates after the pullback -- we choose a single distinguished first-level coordinate which selects the chain, and the coordinates along that chain will carry the prescribed signs. Moving in a row direction then leaves this distinguished coordinate unchanged, so the choice of chain stays fixed. We then truncate these signed functionals to control the Lipschitz constant and choose the Gaussian measure $\Gamma$ in such a way that the directional derivatives will recover the prescribed signs on a set of large $\Gamma$-measure.

\begin{proof}[Proof of Theorem \ref{thm:free}]
Fix $\eta>0$ such that $\frac{1-2\eta}{1+\eta}=\alpha$. Fix a node $t_0$ of length one and let $h=e_{t_0}$. It follows that for every $n \geq 2$ and every $t \in \T$ such that $m_n<|t|\le m_n+n$ we have
\begin{equation}\label{eq:head-annihilates}
 h(e_t^*)=0.
\end{equation}
Let $\nu$ be standard Gaussian measure on $\R$ and let $\Phi$ be its distribution function. For $n \geq 2$ set
$$V_n=U_n \circ\Phi : \R \to \{0,1\}^{m_n}.$$
Under $\nu$, the functions $V_n$ are independent and uniform on $\{0,1\}^{m_n}$.

\bigskip\noindent\emph{Step 1: Lipschitz selectors.}
For every $n\ge2$ and $u \in \{0,1\}^{m_n}$, there are functions $\theta_{n,u}\colon\R\longrightarrow[0,1]$ with pairwise disjoint supports and a common Lipschitz bound $L_n>0$, such that
\begin{equation}\label{eq:selector-good}
 \nu(\{s:\theta_{n,V_n(s)}(s)=1\}) \ge 1-\eta.
\end{equation}
To show this fix $n \geq 2$. By inner regularity choose for every $u \in \{0,1\}^{m_n}$ nonempty compact sets $C_{n,u}\subseteq V_n^{-1}(u)$ such that $\nu(\bigcup_{u \in \{0,1\}^{m_n}} C_{n,u}) \geq 1-\eta$. Since there are only finitely many $u \in \{0,1\}^{m_n}$ and the sets $C_{n,u}$ are pairwise disjoint, we can choose $\rho_n > 0$ small enough that the closed $\rho_n$-neighbourhoods of $C_{n,u}$, $u \in \{0,1\}^{m_n}$, are pairwise disjoint as well. Define $L_n = \rho_n^{-1}$ and the functions $\theta_{n,u}$, $u \in \{0,1\}^{m_n}$, by
$$
 \theta_{n,u}(s) = \max \{0,1 - \rho_n^{-1} \operatorname{dist}(s,C_{n,u})\}.
$$
This finishes the proof of Step 1.

\medskip Note also that for every $s,t \in \R$ we have
\begin{equation}\label{eq:selector-lip}
 \sum_{u \in \{0,1\}^{m_n}}\theta_{n,u}(s)\le1,\qquad
 \sum_{u \in \{0,1\}^{m_n}}|\theta_{n,u}(s)-\theta_{n,u}(t)|
       \le2L_n|s-t|.
\end{equation}
Indeed, it follows from disjointness of the supports of $\theta_{n,u}$, $u \in \{0,1\}^{m_n}$, that for the first sum, at most one summand is nonzero, and for the second sum, at most two summands are nonzero.

Choose $\delta_n>0$ so small that
\begin{equation}\label{eq:small-clipping}
 2\delta_nL_n\le\eta.
\end{equation}

\bigskip\noindent\emph{Step 2: choosing the Gaussian measure.}
Equip $\R^{\T}$ with the product measure $\mathbb{P}=\bigotimes_{t\in\T} \nu$ (recall that $\nu$ is the standard Gaussian probability on $\R$). For each $t \in \T$ let $Z_t: \R^\T \to \R$ be the coordinate projection. Then the maps $Z_t$, $t \in \T$, are independent standard Gaussian random variables under $\mathbb{P}$.

Choose positive numbers $(b_t)_{t \in \T}$ such that for every $n \geq 2$ we have
\begin{equation}\label{eq:gaussian-coefficients}
 b_{t_0}=1,\qquad \sum_{t\in\T}b_t<\infty,\qquad
 \sqrt{\frac{2}{\pi}} \sum_{m_n<|t|\le m_n+n}b_t\le\eta\delta_n.
\end{equation}
Such a choice is possible because the sets $\{t:m_n<|t|\le m_n+n\}$ are pairwise disjoint and none contains $t_0$. Note that the number $\sqrt{\frac{2}{\pi}}$ above is the $L_1$-norm of every $Z_t$, $t \in \T$.

Define for $s \in \R^\T$ the formal series
$$
 G(s)=\sum_{t\in\T}b_tZ_t(s)e_t^*.
$$
By Lemma \ref{lem:gaussian-series} and (\ref{eq:gaussian-coefficients}), $G$ induces a centered nondegenerate Gaussian measure $\Gamma$. This finishes Step 2.

\medskip Note that for $t \in \T$ we have $e_t \circ G = b_t Z_t$ (and in particular $h \circ G=Z_{t_0}$) $\mathbb{P}$-almost everywhere.

For $x \in X$ set
$$
 Y_n(x)=\sum_{m_n<|t|\le m_n+n}|e_t(x)|,
$$
then $Y_n \circ G = \sum_{m_n < |t| \leq m_n + n} b_t |Z_t|$, and thus the conditions \eqref{eq:gaussian-coefficients} and Markov's inequality give
\begin{equation}\label{eq:small-level}
 \int_X Y_n \,d \Gamma \le \eta\delta_n,
 \qquad \Gamma(\{Y_n\ge\delta_n\}) \le \eta.
\end{equation}
Notice that for every $u \in \{0,1\}^{m_n}$ and every signs $\varepsilon = (\varepsilon_1,\dots,\varepsilon_n) \in \{\pm1\}^n$ we have
\begin{equation}\label{eq:level-majorant}
 |\ell_{n,u,\varepsilon}(x)| = \left| \sum_{j=1}^n \varepsilon_j e_{u \frown0^j}(x) \right| \leq Y_n(x).
\end{equation}

\bigskip\noindent\emph{Step 3: a weakly null array in $L_1(\Gamma,X)$.}
Define for $x \in X$, $n \geq 2$ and $j \leq n$
$$
 g_{n,j}(x)=e^*_{V_n(h(x))\frown0^j}.
$$
The map
$$
 J: L_1([0,1],X)\longrightarrow L_1(\Gamma,X),\qquad
 Jf=f \circ \Phi \circ h
$$
is a well-defined linear isometry, because $\Phi(h(G))$ is uniformly distributed on $[0,1]$ -- indeed, for $f \in L_1([0,1],X)$ we have
$$
 \int_0^1 \norm{f(t)}_X dt = \int_X \norm{f(\Phi(h(x)))}_X d \Gamma(x).
$$
Further, $g_{n,j}=Jf_{n,j}$, and thus Proposition~\ref{prop:weak-null} implies that the row-by-row enumeration of the $(g_{n,j})$ is weakly null.

By \cite[Theorem~B]{CuthKalenda}, there is an isometric quotient
$$
 S: L_1(\Gamma,X) \longrightarrow \F(X),\qquad
 \langle Sg,\varphi\rangle
   =\int_X D\varphi(x)[g(x)]\,d\Gamma(x),
       \quad \varphi\in\operatorname{Lip}_0(X),
$$
where $D\varphi$ is the G\^ateaux derivative, which exists $\Gamma$-almost everywhere. Put, for $n \geq 2$ and $j \leq n$, 
$$\mu_{n,j}=Sg_{n,j}.$$
Since $S$ is a contraction, $\norm{\mu_{n,j}} \leq 1$ and the row-by-row enumeration of $(\mu_{n,j})$ is weakly null in $\F(X)$.

\bigskip\noindent\emph{Step 4: the $\ell_1$ estimates for $(\mu_{n,j})$.} Fix $n\ge2$ and scalars $a_1,\ldots,a_n$. Since $\|\mu_{n,j}\|\leq 1$, the upper estimate in \eqref{eq:free-row} follows from the triangle inequality. We will now prove the lower estimate. Choose signs $\varepsilon_1,\dots,\varepsilon_n$ so that $a_j\varepsilon_j=|a_j|$ for every $j \leq n$. For $r \in \R$ write
$$
 \tau_n(r)=\max\{-\delta_n,\min\{r,\delta_n\}\}
$$
and define for $x \in X$
\begin{equation}\label{eq:norming-lipschitz}
 \varphi_{n,\varepsilon}(x)
  =\sum_{u\in\{0,1\}^{m_n}}
       \theta_{n,u}(h(x))\,
       \tau_n\bigl(\ell_{n,u,\varepsilon}(x)\bigr).
\end{equation}
These will be our test functionals to prove the $\ell_1$ estimate. They clearly vanish at zero. We will prove that they are Lipschitz and have the appropriate values on $(\mu_{n,j})$.

For each $x,y \in X$ we have
\begin{align*}
 |\varphi_{n,\varepsilon}(x)-\varphi_{n,\varepsilon}(y)|
 \leq&  \left| \sum_{u \in \{0,1\}^{m_n}} \theta_{n,u}(h(x)) \left(\tau_n(\ell_{n,u,\varepsilon}(x)) - \tau_n(\ell_{n,u,\varepsilon}(y))\right) \right| \\
 &+ \left| \sum_{u \in \{0,1\}^{m_n}} \left( \theta_{n,u}(h(x)) - \theta_{n,u}(h(y)) \right) \tau_n(\ell_{n,u,\varepsilon}(y)) \right| \\
 \leq& \norm{x-y}
       +\delta_n\sum_{u \in \{0,1\}^{m_n}}|\theta_{n,u}(h(x))-\theta_{n,u}(h(y))|\\
 \leq&(1+2\delta_nL_n)\norm{x-y}
 \le(1+\eta)\norm{x-y}.
\end{align*}
Indeed, for the first term in the second inequality we use (\ref{eq:selector-lip}), the fact that $\tau_n$ is $1$-Lipschitz and (\ref{eq:row-functional}); and for the second term we use that $|\tau_n| \leq \delta_n$. The third inequality follows from (\ref{eq:selector-lip}) and the fact that $\norm{h}=1$.

In particular,
\begin{equation}\label{eq:norming-lip-bound}
\norm{\varphi_{n,\varepsilon}}_{\mathrm{Lip}}\le1+\eta,
\end{equation}
and $\varphi_{n,\varepsilon} \in \Lip_0(X)$.

To apply the duality formula from the definition of $S$, we need to compute the G\^ateaux derivative of $\varphi_{n, \varepsilon}$. For $\Gamma$-almost every $x \in X$, let $u=V_n(h(x))$. The directional derivative is
\begin{equation}\label{eq:positive-derivative}
 D\varphi_{n,\varepsilon}(x)[g_{n,j}(x)]
 =\varepsilon_j\theta_{n,u}(h(x))
       \chi_{\{|\ell_{n,u,\varepsilon}(x)|<\delta_n\}}.
\end{equation}
To prove \eqref{eq:positive-derivative}, fix $j \leq n$ and $x\in X$. Put $u=V_n(h(x))$ and $v=g_{n,j}(x)$. By \eqref{eq:head-annihilates}, we have that $h(x+rv)=h(x)$ for every $r\in\mathbb R$ (as $v$ is supported on levels of height at least $2$). Thus, every function $\theta_{n,w}\circ h$ is constant on the line $x+\mathbb R v$.
Moreover, for each $w\in\{0,1\}^{m_n}$, biorthogonality gives
$$
  \ell_{n,w,\varepsilon}(v)
  =\sum_{k=1}^n \varepsilon_k\,
    e_{w\frown 0^k}\bigl(e^*_{u\frown 0^j}\bigr)
  =
  \begin{cases}
    \varepsilon_j, & w=u,\\
    0,             & w\neq u.
  \end{cases}
$$
Consequently, writing $s=\ell_{n,u,\varepsilon}(x)$, we obtain for every $r \in \R$
\begin{equation}\label{eq:phidifference}
    \varphi_{n,\varepsilon}(x+rv)-\varphi_{n,\varepsilon}(x)
  =\theta_{n,u}(h(x))
    \bigl[\tau_n(s+r\varepsilon_j)-\tau_n(s)\bigr].
\end{equation}
By (\ref{eq:norming-lip-bound}), $\varphi_{n,\varepsilon}$ is Lipschitz and thus by \cite[Proposition~2.6(D)]{CuthKalenda} it is G\^ateaux differentiable on a set $A_1 \subseteq X$ of full $\Gamma$-measure. Moreover, each $\ell_{n,w,\varepsilon}$ is a nonzero linear functional and hence has a nondegenerate Gaussian distribution under $\Gamma$. Since there are only finitely many $w\in\{0,1\}^{m_n}$, we have that $|\ell_{n,w,\varepsilon}(x)| \ne \delta_n$ simultaneously for all $w \in \{0,1\}^{m_n}$ on a set $A_2 \subseteq X$ of full $\Gamma$-measure. Note that $\tau_n'(s)=\chi_{(-\delta_n,\delta_n)}(s)$ for $|s| \ne \delta_n$, hence for every $x$ from the set $A_1 \cap A_2$ of full $\Gamma$-measure, we can divide the equation (\ref{eq:phidifference}) by $r$ and send $r \to 0$ to get \eqref{eq:positive-derivative}.

The quantity $\theta_{n,u}(h(x)) \chi_{\{|\ell_{n,u,\varepsilon}(x)|<\delta_n\}}$ is nonnegative everywhere it is defined, and equals one whenever
$$
 \theta_{n,u}(h(x))=1
 \quad\hbox{and}\quad Y_n(x)<\delta_n.
$$
By \eqref{eq:selector-good} and \eqref{eq:small-level}, this happens on a set of $\Gamma$-measure at least $1-2\eta$. Consequently, using the duality formula and (\ref{eq:positive-derivative}), we get
\begin{align*}
 \left\langle\sum_{j=1}^n a_j\mu_{n,j},\varphi_{n,\varepsilon}\right\rangle
 &=\int_X\sum_{j=1}^n a_j
        D\varphi_{n,\varepsilon}(x)[g_{n,j}(x)]\,d\Gamma(x)\\
 &= \int_X \sum_{j=1}^n a_j \varepsilon_j\theta_{n,V_n(h(x))}(h(x))
       \chi_{\{|\ell_{n,V_n(h(x)),\varepsilon}(x)|<\delta_n\}} d \Gamma(x) \\
 &\ge(1-2\eta)\sum_{j=1}^n|a_j|.
\end{align*}
Hence, it follows from \eqref{eq:norming-lip-bound} that
$$
 \norm{\sum_{j=1}^n a_j\mu_{n,j}}_{\mathcal F(X)}
 \geq \frac{1}{1+\eta} \left| \left\langle\sum_{j=1}^n a_j\mu_{n,j},\varphi_{n,\varepsilon}\right\rangle \right| \geq \frac{1-2\eta}{1+\eta}\sum_{j=1}^n|a_j|
 =\alpha \sum_{j=1}^n|a_j|,
$$
which is the required uniform lower estimate in \eqref{eq:free-row}.

Lemma~\ref{lem:arrays} now shows that $\F(X)$ fails property (R).
\end{proof}

\section*{Declaration of AI assistance}

The author acknowledges the use of OpenAI's language models (accessed through ChatGPT) in developing this paper. The models were used to explore mathematical ideas, suggest approaches to intermediate problems, and develop and refine proofs. The models were also used to critically examine the mathematical arguments and improve the presentation of the manuscript. The author takes full responsibility for the contents of the paper.

\end{document}